\documentclass[11pt]{article}
\usepackage[T1]{fontenc}
\usepackage[utf8]{inputenc}
\usepackage{lmodern,microtype,needspace}
\usepackage[a4paper,margin=0.80in]{geometry} 
\usepackage{amsmath,amssymb,amsthm,mathtools,bm,mathrsfs}
\usepackage{enumitem,graphicx,booktabs,array}
\usepackage{tabularx}
\usepackage{xcolor}
\usepackage[numbers,sort&compress]{natbib}
\usepackage{xurl}
\usepackage[colorlinks=true,linkcolor=blue!45!black,citecolor=blue!45!black,urlcolor=blue!45!black]{hyperref}
\usepackage[capitalise,noabbrev]{cleveref}
\usepackage{bookmark}

\pdftrailerid{}
\input{glyphtounicode}
\input{glyphtounicode-cmex}
\newtheorem{theorem}{Theorem}[section]
\newtheorem{lemma}[theorem]{Lemma}
\newtheorem{proposition}[theorem]{Proposition}
\newtheorem{corollary}[theorem]{Corollary}
\newtheorem{example}[theorem]{Example}
\theoremstyle{definition}

\theoremstyle{remark}
\newtheorem{remark}[theorem]{Remark}
\numberwithin{equation}{section}

\setlist[enumerate]{itemsep=.3em,topsep=.5em}
\setlist[itemize]{itemsep=.2em,topsep=.4em}
\title{\bfseries
Sharp regularity for vertex and Neumann controls
of time-fractional waves on metric graphs
}

\author{
Vaibhav Mehandiratta$^{1}$%
\thanks{Corresponding author. Email:
\href{mailto:vaibhavm@goa.bits-pilani.ac.in}
{vaibhavm@goa.bits-pilani.ac.in}}
\hspace{0.8em}
Shambhavi Manerikar$^{1}$%
\thanks{Email:
\href{mailto:p20250052@goa.bits-pilani.ac.in}
{shambhavimanerikar@gmail.com}}
\hspace{0.8em}
Günter Leugering$^{2}$%
\thanks{Email:
\href{mailto:guenter.leugering@fau.de}
{guenter.leugering@fau.de}}
\\[8pt]
\small $^{1}$Department of Mathematics,
Birla Institute of Technology and Science, Pilani,\\
\small K K Birla Goa Campus, Zuarinagar,
Sancoale, Goa 403726, India\\[4pt]
\small $^{2}$Department of Mathematics,
Friedrich-Alexander-Universität Erlangen-Nürnberg (FAU),\\
\small and Speinshart Science Center for AI and SuperTech (SSC), Germany
}
\date{}

\hypersetup{
pdftitle={Sharp regularity for vertex and Neumann controls of time-fractional waves on metric graphs},
pdfauthor={Vaibhav Mehandiratta; Shambhavi Manerikar; Günter Leugering}}
\begin{document}
\maketitle

\begin{abstract}
We determine the temporal regularity of Kirchhoff junction controls and Neumann boundary controls for time-fractional wave equations on finite metric graphs. For $1<\alpha<2$, the critical control space is
$H^{(2-\alpha)/4}(0,T;\mathbb R^m)$ for $m$ controlled vertices. We attain this endpoint and establish
energy estimates for spatially bounded principal and drift coefficients satisfying a weighted Dini condition in time, with a bounded measurable potential. Mixed Dirichlet and natural conditions are allowed, including an empty Dirichlet set. A graph trace inequality and a weighted Schur estimate yield the critical regularity estimate for autonomous symmetric operators, which is extended to nonautonomous operators by freezing the coefficients. Using localized spectral estimates and controls concentrated near the terminal time, we prove that the exponent \(s_\alpha=(2-\alpha)/4\) is sharp for each fixed problem and every nonzero fixed control direction. For nontrivial vertex controls,
the terminal displacement map is noncompact at the critical exponent,
compact at every larger exponent, and not surjective onto the energy
space. For positive self-adjoint autonomous operators, we characterize approximate terminal displacement reachability in terms of the traces of eigenfunctions at the controlled vertices.
As an application, fractional duality gives quadratic optimality systems
with the critical temporal Sobolev penalty for vertex controls.
\end{abstract}

\section{Introduction}\label{sec:introduction}

Controls concentrated at vertices are natural inputs for evolution equations on
networks. At junctions, such controls represent imposed loads in a flux balance, whereas at leaves (boundary vertices) they prescribe a boundary flux. They also present a
regularity problem: point evaluation is bounded on the graph energy
space, but a vertex source is generally not an $L^2$ function on the
graph. For time-fractional wave equations, this distinction changes the temporal
control space required to retain the
desired energy regularity of the state. In this paper, we identify that
space, including its critical endpoint, for operators with
time-dependent and spatially bounded coefficients.

Let $\Gamma$ be a finite connected metric graph without self-loops
and with at least one edge. Choose a possibly empty set
$\mathcal V_D$ of Dirichlet leaves, and denote the set of free vertices by
$\mathcal V_F=\mathcal V\setminus\mathcal V_D$.
Let $H=L^2(\Gamma)$ and let $V$ be the continuous graph $H^1$ space
with zero values on $\mathcal V_D$, equipped with its full $H^1$ norm.
For selected free vertices $\nu_1,\ldots,\nu_m$,
define the control operator $B:\mathbb R^m\to V'$ by
$\langle Bu,v\rangle=\sum_{j=1}^{m} u_jv(\nu_j)$. For a time-dependent control
$u=(u_1,\ldots,u_m)$, the term $Bu(t)$ represents
the prescribed flux inputs at the selected vertices. In particular, a control at a degree-one
vertex prescribes its natural boundary flux. We study
\begin{equation}\label{eq:intro-state}
 \partial_t^\alpha(y-a^0-ta^1)+\mathcal A(t)y=F+Bu,
 \qquad 1<\alpha<2,
\end{equation}
with $a^0\in V$, $a^1\in H$ and $F\in L^2(0,T;H)$. The time-fractional derivative $\partial_t^\alpha$ is defined
as the inverse of the left fractional integral (See Section \ref{fraccalc}). The spatial operator $\mathcal A(t):V\to V'$ is induced by the bilinear form
\begin{equation}\label{eq:intro-form}
 \mathcal B_t(y,v)=\int_\Gamma
 (a y_xv_x+b y_xv+d yv_x+c yv)\,dx.
\end{equation}
Here $a$ is uniformly positive, and $a,b,d$ admit a common time modulus $\omega$ in $L^{\infty}{(\Gamma)}$, i.e., $\sum_{g\in\{a,b,d\}}\|g(t)-g(s)\|_{L^{\infty}(\Gamma)}
\le\omega(|t-s|)$, satisfying the weighted Dini condition
$\int_0^T\omega(r)r^{\alpha/2-2}\,dr<\infty$.
In particular, a H\"older exponent $\beta>1-\alpha/2$ suffices.
The potential $c$ is assumed to be bounded and measurable. No spatial derivative
of a coefficient and no smallness of either drift is assumed.

Since $Bu$ is a functional on $V$ rather than an $H$-valued source,
the energy estimate for distributed $L^2$ forcing does not apply directly.
We therefore seek the least temporal Sobolev exponent $s\geq 0$ for which the
vertex-input map,
is bounded from $H^s(0,T;\mathbb R^m)$ into $L^\infty(0,T;V)$.
We establish that the critical control space and its temporal exponent are
\begin{equation}\label{eq:intro-critical}
    u\in H^{s_\alpha}(0,T;\mathbb R^m),\qquad
    s_\alpha=\frac{2-\alpha}{4}.
\end{equation}
Since $0<s_\alpha<1/4$, the critical space imposes no temporal endpoint values on the control $u$.
The main contributions are:
\begin{enumerate}[label=(\roman*),leftmargin=*]
\item \emph{Attainment of the physical-flux endpoint.}
Lemma~\ref{lem:vertex-endpoint} establishes the autonomous estimate in $C([0,T];V)$. Theorem~\ref{thm:wellposed} extends this estimate to nonautonomous forms under the weighted Dini condition and proves the energy estimates in \eqref{eq:state-estimate}, including the regularity
$H^1(0,T;H)\cap L^\infty(0,T;V)$.

\item \emph{Necessity for each fixed problem and direction.}
For every fixed graph, boundary partition and coefficient field satisfying the assumptions of the theorem, and every fixed nonzero control direction
$q\in\mathbb R^m$, Theorem~\ref{thm:universal-sharpness} rules out an $H^s(0,T)$-to-$L^\infty(0,T;V)$ estimate 
for inputs of the form $u(t)=qf(t)$ with $0\leq s<s_\alpha$, even on smooth inputs.
\item \emph{Terminal displacement.}
With at least one controlled vertex, the zero-data terminal displacement
map $u\mapsto y_u(T)$ into $V$ is noncompact at $s_\alpha$ and compact for every larger exponent
(Corollary~\ref{cor:terminal-compactness}). It differs from its frozen
symmetric counterpart by a compact operator and is not onto $V$
(Proposition~\ref{prop:compact-freezing} and
Theorem~\ref{thm:terminal-nonsurjectivity}). For positive self-adjoint
autonomous operators, Proposition~\ref{prop:autonomous-density}
further characterizes dense range by controlled traces on each eigenspace.
\end{enumerate}

The derivation of the energy estimate proceeds in two stages. First, a multiplicative graph trace
inequality yields a local spectral-mass bound for every positive symmetric form inducing a norm equivalent to the energy norm. A weighted Schur
estimate then proves the autonomous control estimate at the critical exponent $s_\alpha$, uniformly
over the Galerkin spaces, without requiring individual eigenfunction bounds.
Second, the decomposition
\begin{gather*}
 \mathcal A(t)=\mathcal S(t)+L(t),\qquad
 \mathfrak s_t(y,v)=\int_\Gamma
 [a y_xv_x+d(yv_x+y_xv)+\kappa yv]\,dx,\\
 L(t)y=(b-d)y_x+(c-\kappa)y,
\end{gather*}
with $\mathcal S(t)$ induced by $\mathfrak s_t$ and $\kappa$ sufficiently
large, makes $\mathcal S(t)$ symmetric and coercive and $L(t):V\to H$ is uniformly
bounded. Freezing
$\mathcal S$ at a fixed observation time yields the form difference $\mathcal S(t)-\mathcal S(s)$ bounded
by $\omega(|t-s|)$ in $\mathcal L(V,V')$. The displacement estimate uses the integrable
kernel $\omega(r)/r$, while the ordinary velocity estimate requires
$\omega(r)r^{\alpha/2-2}\in L^1(0,T)$. No coefficient is differentiated. Further, to establish sharpness, we use
disjoint local test functions to obtain a matching lower bound for the spectral mass associated with every nonzero signed combination of vertex traces.
A control concentrated near the terminal time $T$ then yields a lower bound for the solution associated with the frozen operator, and the
weighted Dini condition makes the time-dependent remainder smaller by a factor tending to zero with the duration of the control pulse.

To establish compactness of the difference between the
nonautonomous and frozen terminal maps, we use the sharper decay $E_{\alpha,\alpha}(-x)=O(x^{-2})$, which ensures compactness of the frozen kernel from $V'$ to $V$ away from the terminal time. The short-time contribution to the remainder tends to zero in operator norm. After normalization by the square root of the frozen operator, we construct a sequence of $H$-normalized eigenfunctions whose adjoint observations tend to zero. This obstructs surjectivity of the terminal map onto $V$, including when every free vertex is controlled.

Fractional diffusion-wave equations and their relation to memory models are discussed in~\cite{Mainardi,MG,MLP}. Autonomous spectral solution theory is developed in~\cite{SY}, and the fractional Sobolev-domain
formulation in~\cite{GLY,KRY}; see~\cite{KY} for nonautonomous diffusion. For $1<\alpha<2$, Huang and Yamamoto~\cite[Theorem~4]{HY} (see also the correction~\cite{HYcorr}) establish the corresponding
energy estimates for time-fractional wave equations with distributed $L^2$ forcing on a Euclidean domain.
Van Bockstal~\cite{VB} treats a divergence drift under spatial divergence regularity, Peng and Zhou~\cite{PZ} allow spatially bounded principal coefficients with Lipschitz time dependence, and Dong and Liu~\cite{DL} treat both drift placements in a weighted mixed-norm
theory with small-oscillation assumptions on the principal coefficients. Time-modulus assumptions for nonautonomous forms are established in first-order maximal regularity by Haak and Ouhabaz~\cite{HO}; Achache~\cite{A22} studies nonautonomous fractional maximal regularity for orders in $(0,1)$. Here the weight $r^{\alpha/2-2}$ comes from the ordinary velocity kernel in the wave range. The proof treats the full form \eqref{eq:intro-form} and the singular input $Bu$ within one energy argument.

Graph form methods are standard~\cite{BK,FMS,Mugnolo}; a fractional wave equation on a regular metric tree is studied in~\cite{SAK}. For $0<\alpha<1$, Mehandiratta et al.~\cite[Theorems~4.1--4.2]{MML21} study subdiffusion on star graphs with the autonomous Laplacian, simultaneous distributed and exterior Dirichlet controls, and a
Caputo-derivative graph-norm penalty for the boundary input. Their boundary optimality equation and constrained variational inequality already have a nonlocal temporal structure. For general finite graphs, their nonautonomous diffusion theorem~\cite[Theorem~3.1]{MML23} treats space--time dependent principal and potential coefficients and $L^2(0,T;V_0')$ sources, where $V_0$ vanishes at all leaves. By continuity of internal vertex evaluation, this source class also admits internal vertex loads in the weak formulation. The energy regularity of the wave equation and the sharp temporal regularity of vertex flux controls
investigated here distinguish the present work from that weak subdiffusive theory.

Mehandiratta et al.~\cite{MML26} study distributed and boundary optimal controls for space--time fractional parabolic equations on metric graphs, with a spatial fractional Sturm--Liouville operator. They establish weak well-posedness, derive an adjoint optimality system and develop a numerical scheme. Here the spatial operator is local and second order, and the main question is the
sharp temporal regularity of Kirchhoff and Neumann flux inputs in the wave range $1<\alpha<2$. The optimal control results build on this regularity theory; see also~\cite{AOS} for analysis and discretization of a related fractional control problem.

The autonomous estimate is closely related to spectral admissibility theory, where admissibility refers to the boundedness of the input-to-state operator between the prescribed control and state spaces. Haak et al.~\cite{HJPP} study diagonal Volterra systems with an ordinary input integral and an $L^2$ input norm; their examples include Neumann controls. The relation between their input convention and ours can be seen through the following substitution. For zero initial data and
zero distributed forcing, and a frozen operator $S$, we have
\[
 y+J_{0+}^{\alpha}Sy=J_{0+}^{\alpha}Bu=J_{0+}^1Bv,
 \qquad v=J_{0+}^{\alpha-1}u,
\]
where $J_{0+}^{\gamma}$ denotes the left fractional integral of order $\gamma$, defined in Section~\ref{sec:framework}. Under this substitution, our critical input space becomes $H_{r_\alpha}(0,T;\mathbb R^m)$ with $r_\alpha=\alpha-1+s_\alpha=(3\alpha-2)/4$ and the inverse-integral norm of~\eqref{eq:fractional-domain}.
Consequently, the estimate requires admissibility in this smoother input space; the substitution does not reduce it to an $L^2$ admissibility estimate with the same physical input and energy space. Chen and Yi~\cite[Theorem~2.2, Proposition~2.6]{CY2021} give sufficient
transfer conditions for infinite-time observation admissibility and exact observability of autonomous Volterra systems. Their differential memory
kernel belongs to $H^1(\mathbb R_+)$, and the transform of the associated integral kernel must map the right half-plane into itself. Among their applications,
Example~3.3 considers a value observation at a Neumann endpoint with an $L^2$ state norm. For the same-generator Caputo-wave resolvent, $\widehat k(z)=z^{-\alpha}$, $1<\alpha<2$, fails this half-plane condition. The cited transfer results therefore do not directly provide the present finite-time estimate for vertex flux controls in the energy space.

Temporal Sobolev admissibility has also been studied within
the abstract semigroup framework. Paunonen et al.~
\cite[Theorems~3.9 and~5.3]{PSV} relate smoother controls to extrapolation-space estimates and high-frequency resolvent bounds for $C_0$ semigroups, including classical wave groups and their quadratic operator pencils. For the frozen problem, the corresponding input multiplier is $(z^\alpha+S)^{-1}B$. The spectral-mass bound gives
$\|S^{1/2}(S+(i\xi)^\alpha)^{-1}B\|
\lesssim|\xi|^{-\alpha/4}$ for $|\xi|\geq1$. At the critical exponent $s_\alpha$, this pointwise bound alone
yields regularity in $H^{s_\alpha+\alpha/4}(0,T;V)=H^{1/2}(0,T;V)$, which does not embed into $C([0,T];V)$.
Lemma~\ref{lem:vertex-endpoint} establishes the desired
$C([0,T];V)$ estimate at the endpoint by estimating the
integrated spectral dual pairing. The cited abstract theorems therefore do not directly provide the endpoint estimate for vertex flux controls proved here,
nor do they establish sharpness for each fixed problem or
the nonautonomous terminal-map comparison.

Regarding the spectral properties of metric graphs,
Borthwick et al.~\cite{BHJ} prove an exact local Weyl law
at vertices for the standard Kirchhoff--Neumann Laplacian.
In the present setting, two-sided spectral-mass bounds follow from form bounds and localized test functions, without requiring coefficient traces or an exact spectral asymptotic. In the context of trace regularity, Loreti and Sforza~\cite{LS} prove normal-trace hidden regularity for autonomous homogeneous Caputo waves.

Concerning the reachability of time-fractional wave equations, Warma~\cite[Theorems~2.5--2.6]{WarmaBoundary} proves density of $(u(T),u_t(T))$ in $L^2(\Omega)\times D(A_B^{1/\alpha})'$ for autonomous Caputo waves on smooth domains with symmetric elliptic $A_B$ and Dirichlet or strictly positive Robin conditions, using smooth boundary controls. His Robin representation~\cite[eq.~(3.16)]{WarmaBoundary} uses the same physical-input kernel, and analytic-duality and eigenspace argument is a precursor to that of Proposition~\ref{prop:autonomous-density}. In contrast, we investigate the terminal displacement map
$\mathcal E_T:H^{s_\alpha}(0,T;\mathbb R^m)\to V$,
defined by $\mathcal E_Tu=y_u(T)$ for zero initial data and
zero distributed forcing. We show that this map is bounded,
noncompact and not surjective onto $V$. Example~\ref{ex:autonomous-density} gives dense proper range for a Neumann-controlled interval and nondense range on a star graph. Terminal displacement null controllability is a distinct range-inclusion question (Section~\ref{sec:terminal-reachability}). L\"u and Zuazua~\cite{LZ} instead require the state to remain zero
for every $t\geq T$ after the control stops; their higher-order discussion includes noninteger orders above one.
Loreti and Sforza~\cite[Section~3]{LSHUM} formulate a Hilbert uniqueness method (HUM) approach for Dirichlet inputs and joint displacement--velocity targets in $L^2(\Omega)\times H^{-1}(\Omega)$. The direct and inverse estimates needed for exact reachability remain open in that work. Our results concern Kirchhoff and Neumann flux inputs and impose no condition on the final ordinary velocity or the remaining memory.

The rest of the paper is organised as follows. Section~\ref{sec:framework} introduces the graph and fractional framework. Section~\ref{sec:wellposedness} establishes the uniform autonomous estimate, well-posedness for the nonautonomous problem, sharpness of the control exponent, terminal compactness and failure
of exact terminal displacement reachability, followed by the autonomous density criterion and examples. Section~\ref{sec:control} presents a unified quadratic optimal control theorem covering distributed and vertex controls. Fractional duality identifies the adjoint in both cases; the Sobolev penalty for vertex controls leads to a Sobolev-space projection rather than the pointwise projection associated with a distributed $L^2(0,T;H)$ penalty. Finally, Section~\ref{sec:conclusion} summarises the main findings and identifies questions that remain unresolved.

\section{Graph and fractional framework}\label{sec:framework}
We first specify the common energy space and the fractional domains used for the forward and backward equations. All spaces and coefficients are real. For a Hilbert space $X$, $L^p(0,T;X)$ denotes the usual Bochner space of strongly measurable functions, identified almost everywhere, with finite norm
\[
\begin{aligned}
 \|f\|_{L^p(0,T;X)}
 =\left(\int_0^T\|f(t)\|_X^p\,dt\right)^{1/p},\qquad 1\le p<\infty,
 \|f\|_{L^\infty(0,T;X)}
 =\operatorname*{ess\,sup}_{0<t<T}\|f(t)\|_X.
\end{aligned}
\]
For scalar-valued functions, the target space is omitted. We write $H^s(0,T;X)$ for the usual Hilbert Sobolev space; it is distinct from the inverse-integral domain $H_\beta(0,T;X)$ defined below. Duality brackets refer to $V'\times V$, and
$(\cdot,\cdot)_H$ denotes the inner product of $H=L^2(\Gamma)$. Constants denoted by $C$ may change from line to line. Their dependence in the main estimate is specified in Theorem~\ref{thm:wellposed}.

\subsection{The graph space and its projections}

The projections below are chosen to approximate both energy-space functions
and dual-space sources, as required in the Galerkin and fractional duality arguments.
\phantomsection\label{ass:graph}
\paragraph{Standing graph hypotheses (G).}
Let $\Gamma=(\mathcal V,\mathcal E)$ be a finite connected metric
graph without self-loops and with at least one edge. Each oriented
edge $e_i$ is identified with $(0,\ell_i)$, where
$0<\ell_i<\infty$. Multiple edges and cycles are allowed.
Let $\partial\Gamma$ denote the degree-one vertices and choose
$\mathcal V_D\subseteq\partial\Gamma$, possibly empty. Set
$\mathcal V_F=\mathcal V\setminus\mathcal V_D$ and
$\mathcal V_{\rm int}=\mathcal V\setminus\partial\Gamma$.
Write $I(v_j)=\{i:e_i\text{ is incident to }v_j\}$.
The incidence number $o_{ij}$ is $-1$ at the initial endpoint of
$e_i$, $+1$ at its final endpoint, and zero otherwise.

With edgewise derivatives understood throughout, set
\begin{equation}\label{eq:graph-H}
 H=\bigoplus_{i=1}^{|\mathcal E|}L^2(0,\ell_i),
 \qquad (u,v)_H=\sum_i\int_0^{\ell_i}u_i v_i\,dx.
\end{equation}
\begin{equation}\label{eq:graph-V}
 \begin{gathered}
 V=\left\{v\in\bigoplus_i H^1(0,\ell_i):
 \begin{array}{l}
 v_i(v_j)=v_r(v_j),\ i,r\in I(v_j),~~v_j\in\mathcal V_{\rm int},\\
 v(v_j)=0,\quad v_j\in\mathcal V_D
 \end{array}\right\},\\
 \|v\|_V^2=\|v\|_H^2+\|v_x\|_H^2 .
 \end{gathered}
\end{equation}
Continuity and the Dirichlet values are built into $V$;
flux conditions are not. Natural conormal conditions at free vertices, including leaves, are encoded in the bilinear form and the vertex inputs; see the \hyperref[par:state-flux]{flux interpretation} following Theorem~\ref{thm:wellposed}. The use of the full norm avoids the need for a Poincar\'e inequality or a mean-zero restriction, even when $\mathcal V_D=\varnothing$. Compactness of the edgewise Sobolev embeddings and density of edge-interior smooth functions give the compact, dense Gelfand triple $V\hookrightarrow H\equiv H'\hookrightarrow V'$; see~\cite{BK,Mugnolo}. We identify $H$ with a subspace of $V'$ through the canonical embedding defined by $\langle h,v\rangle=(h,v)_H$ for $h\in H$ and $v\in V$.

To construct Galerkin spaces, we consider the symmetric and coercive reference bilinear form $(u_x,v_x)_H+(u,v)_H$ on $V$. Its positive self-adjoint realization $I-\Delta_D$ has compact
resolvent, where $\Delta_D$ denotes the graph Laplacian with Dirichlet conditions on $\mathcal V_D$ and homogeneous Kirchhoff conditions at every free vertex, including Neumann conditions at free leaves \cite[Section~3.1]{BK}. Consequently, there exists an $H$-orthonormal basis
$(\Phi_k)_{k\ge1}\subset V$ satisfying
\begin{equation}\label{eq:eigenbasis}
 (\Phi_{k,x},v_x)_H+(\Phi_k,v)_H
 =\rho_k(\Phi_k,v)_H\quad(v\in V),\qquad
 1\le\rho_1\le\rho_2\le\cdots\longrightarrow\infty .
\end{equation}
When $\mathcal V_D=\varnothing$, the normalized constant function is the first eigenfunction, with $\rho_1=1$; it is retained. The shift by the identity does not change the evolution equation. Let $V_N=\operatorname{span}\{\Phi_1,\ldots,\Phi_N\}$ and let $P_N$ be the $H$-orthogonal projection onto $V_N$. Its extension to $V'$ is defined by
\begin{equation}\label{eq:projection-dual}
 \langle P_N f,v\rangle=\langle f,P_Nv\rangle,
 \qquad f\in V',\ v\in V.
\end{equation}

\begin{lemma}\label{lem:projections}
For $X\in\{V,H,V'\}$, the projections $P_N$ are contractions on
$X$ and converge strongly to the identity on $X$ and on $L^2(0,T;X)$.
They commute with bounded time-convolution operators. In particular,
they commute with the fractional integrals defined below and with
their inverses on the corresponding domains.
\end{lemma}
\begin{proof}
By \eqref{eq:eigenbasis} and completeness in $H$,
$(\rho_k^{-1/2}\Phi_k)_{k\geq1}$ is an orthonormal basis of $V$.
Writing $v_k=(v,\Phi_k)_H$ and $f_k=\langle f,\Phi_k\rangle$,
Parseval's identity and duality give
\[
 \|v\|_V^2=\sum_{k\geq1}\rho_k|v_k|^2,
 \qquad
 \|f\|_{V'}^2=\sum_{k\geq1}\rho_k^{-1}|f_k|^2.
\]
Since $P_N$ truncates the corresponding spectral expansions,
these identities, together with Parseval's identity in $H$,
give contraction and strong convergence in all three spaces.
Dominated convergence yields the $L^2(0,T;X)$ statement.

Since bounded linear operators commute with Bochner integration,
$P_N$ commutes with time convolutions with scalar kernels.
In particular, $P_NJ_{0+}^{\beta}=J_{0+}^{\beta}P_N$.
If $w=J_{0+}^{\beta}g$, then
$P_Nw=J_{0+}^{\beta}P_Ng$, and consequently
$\partial_t^\beta P_Nw=P_N\partial_t^\beta w$.
The same argument applies to the right-sided fractional
integrals and their inverses.
\end{proof}

\subsection{Fractional domains and initial data}\label{fraccalc}

We use inverse fractional integrals to incorporate initial data into the
operator domain, without assuming classical time derivatives of the state.

For a Hilbert space $X$ and $\beta>0$, define
\begin{equation}\label{eq:fractional-integral}
 (J_{0+}^\beta f)(t)=\frac1{\Gamma(\beta)}
 \int_0^t(t-s)^{\beta-1}f(s)\,ds,
 \qquad f\in L^2(0,T;X).
\end{equation}
This bounded injective operator satisfies
$J_{0+}^\beta J_{0+}^\gamma=J_{0+}^{\beta+\gamma}$.
We define
\begin{equation}\label{eq:fractional-domain}
 H_\beta(0,T;X)=J_{0+}^\beta L^2(0,T;X),
 \qquad \partial_t^\beta=(J_{0+}^\beta)^{-1},
 \qquad \|g\|_{H_\beta(0,T;X)}=\|\partial_t^\beta g\|_{L^2(0,T;X)}.
\end{equation}
The inverse norm makes $H_\beta(0,T;X)$ a Hilbert space. We also set
$J_{0+}^0=I$ and $H_0(0,T;X)=L^2(0,T;X)$. This definition applies to every
positive order, including the orders $\alpha-1$ and $2-\alpha$
that occur in the energy estimate.

We recall the domain characterization used below
\cite{GLY,KRY}. For $0<\theta\le1$,
\begin{equation}\label{eq:domain-characterization}
 H_\theta(0,T;X)=
 \begin{cases}
 H^\theta(0,T;X),&0<\theta<\tfrac12,\\
 \{g\in H^{1/2}(0,T;X):\displaystyle\int_0^Tt^{-1}\|g(t)\|_X^2\,dt<\infty\},
 &\theta=\tfrac12,\\
 \{g\in H^\theta(0,T;X):g(0)=0\},&\tfrac12<\theta\le1.
 \end{cases}
\end{equation}
For $0<\theta<1$ the recursive description is
\begin{equation}\label{eq:domain-recursion}
 H_{1+\theta}(0,T;X)=\{g\in H^1(0,T;X):g(0)=0,\ g'\in H_\theta(0,T;X)\}.
\end{equation}
The recursion follows from $J_{0+}^{1+\theta}=J_{0+}^1J_{0+}^{\theta}$
and the characterization of $J_{0+}^1L^2(0,T;X)$
as the subspace of $H^1(0,T;X)$ with zero initial trace. The scalar norm equivalences extend coordinatewise in an orthonormal basis of $X$, followed by Parseval's identity and Tonelli's theorem.
The inverse norm is equivalent to the indicated Sobolev norm away from the critical orders. At $\theta=1/2$ it is equivalent to
\[
 \left(\|g\|_{H^{1/2}(0,T;X)}^2+
 \int_0^Tt^{-1}\|g(t)\|_X^2\,dt\right)^{1/2};
\]
at order $3/2$ the corresponding additional term is
$\int_0^Tt^{-1}\|g'(t)\|_X^2\,dt$. These weighted terms are part of the norm at the critical orders;
the inherited unweighted Sobolev norm does not suffice.
Since $0<s_\alpha<1/4$, \eqref{eq:domain-characterization} gives $H_{s_\alpha}(0,T;\mathbb R^m)
=H^{s_\alpha}(0,T;\mathbb R^m)$ with equivalent norms.
Thus, every control in the critical space admits the representation $u=J_{0+}^{s_\alpha}g$ with $g\in L^2(0,T;\mathbb R^m)$.

Regarding the initial traces, $g\in H_\beta(0,T;X)$ has $g(0)=0$ for $\beta>1/2$, and $g'(0)=0$ for $\beta>3/2$, with traces in $X$. For $1<\alpha<2$, the equation for the state will be imposed on $y-a^0-ta^1\in H_\alpha(0,T;V')$. For a smooth function $y$ with $y(0)=a^0$ and $y'(0)=a^1$, this gives the usual Caputo expression
\[
 \partial_t^\alpha(y-a^0-ta^1)=J_{0+}^{2-\alpha}y''.
\]
The domain formulation remains meaningful for the weaker time regularity of the solutions considered here. The interpretation of the initial velocity at and below $\alpha=3/2$ is made explicit after Theorem~\ref{thm:wellposed}.

\subsection{Backward derivative and fractional duality}

For the adjoint equation the analogous construction is based at the final time. The following duality identity will be used both for uniqueness and for the optimality system.

To this end, let $\mathcal R_T f(t)=f(T-t)$. The right fractional integral, its domain and
its inverse are
\begin{align}
 J_{T-}^\beta&=\mathcal R_T J_{0+}^\beta\mathcal R_T,
 & (J_{T-}^\beta f)(t)&=\frac1{\Gamma(\beta)}
 \int_t^T(s-t)^{\beta-1}f(s)\,ds,\label{eq:right-integral}\\
 H_{\beta,T}(0,T;X)&=\mathcal R_T H_\beta(0,T;X),
 &\partial_{T-}^\beta&=(J_{T-}^\beta)^{-1}
 =\mathcal R_T\partial_t^\beta\mathcal R_T.\label{eq:right-derivative}
\end{align}
In particular, $p\in H_{\alpha,T}(0,T;V')$ means
$p(T-\cdot)\in H_\alpha(0,T;V')$ and encodes homogeneous terminal
data in the reflected sense. The domains of the forward and
backward derivatives are distinct.

The following fractional duality identity extends integration by parts to the energy and dual spaces needed in the state and adjoint equations.

\begin{lemma}\label{lem:duality}
Let $\beta>0$, $u\in L^2(0,T;V)\cap H_\beta(0,T;V')$, and
$p\in L^2(0,T;V)\cap H_{\beta,T}(0,T;V')$. Then
\begin{equation}\label{eq:fractional-duality}
 \int_0^T\langle\partial_t^\beta u,p\rangle\,dt
 =\int_0^T\langle\partial_{T-}^\beta p,u\rangle\,dt.
\end{equation}
\end{lemma}
\begin{proof}
For scalar functions, Fubini's theorem gives
$(J_{0+}^\beta)^*=J_{T-}^\beta$ on $L^2(0,T)$.
If $w=J_{0+}^\beta f$ and $z=J_{T-}^\beta h$, then
\[
 (\partial_t^\beta w,z)_{L^2(0,T)}
 =(f,J_{T-}^\beta h)_{L^2(0,T)}
 =(J_{0+}^\beta f,h)_{L^2(0,T)}
 =(w,\partial_{T-}^\beta z)_{L^2(0,T)}.
\]
Let $u_N=P_Nu=\sum_{k=1}^N u_k\Phi_k$ and
$p_N=P_Np=\sum_{k=1}^N p_k\Phi_k$, where
$u_k=(u,\Phi_k)_H$ and $p_k=(p,\Phi_k)_H$.
By the fractional-domain assumptions,
$u_k\in H_\beta(0,T)$ and $p_k\in H_{\beta,T}(0,T)$.
Applying the scalar identity to these coordinates and summing gives
\[
\begin{aligned}
 \int_0^T\langle\partial_t^\beta u_N,p_N\rangle\,dt=\sum_{k=1}^N\int_0^T(\partial_t^\beta u_k)p_k\,dt=\sum_{k=1}^N\int_0^T u_k(\partial_{T-}^\beta p_k)\,dt=\int_0^T\langle\partial_{T-}^\beta p_N,u_N\rangle\,dt.
\end{aligned}
\]
Lemma~\ref{lem:projections} gives strong convergence of
$u_N$ and $p_N$ in $L^2(0,T;V)$ and of their respective
fractional derivatives in $L^2(0,T;V')$. By the Cauchy--Schwarz inequality, both duality pairings therefore converge in $L^1(0,T)$, proving \eqref{eq:fractional-duality}.
\end{proof}
The argument uses the adjoint relation for the bounded fractional integrals directly and requires no additional endpoint regularity.

\section{Sharp energy regularity for vertex inputs}\label{sec:wellposedness}
We establish the energy estimate for the full time-dependent form by first considering an autonomous auxiliary problem and then freezing the coefficients. We subsequently prove that the control exponent cannot be lowered. The terminal-map results exploit both
the upper and lower estimates.

Fix $1<\alpha<2$ and put $s_\alpha=(2-\alpha)/4$. The real coefficients
satisfy
\begin{equation}\label{eq:coefficients}
\begin{gathered}
a,b,d\in C([0,T];L^\infty(\Gamma)),\qquad
c\in L^\infty((0,T)\times\Gamma),\\
0<\sigma_0\le a(x,t)\le\sigma_1
\quad\text{for a.e. }x\in\Gamma\text{ and every }t\in[0,T].
\end{gathered}
\end{equation}
For a continuous nondecreasing modulus
$\omega:[0,T]\to[0,\infty)$ with $\omega(0)=0$, assume
\begin{equation}\label{eq:time-modulus}
 \|a(t)-a(s)\|_{L^\infty(\Gamma)}+\|b(t)-b(s)\|_{L^\infty(\Gamma)}
 +\|d(t)-d(s)\|_{L^\infty(\Gamma)}\le\omega(|t-s|),
 \qquad s,t\in[0,T],
\end{equation}
and the weighted Dini condition
\begin{equation}\label{eq:weighted-dini}
 \mathfrak D_\alpha(\omega)
 :=\int_0^T\omega(r)r^{\alpha/2-2}\,dr<\infty.
\end{equation}
In particular,
$\int_0^T\omega(r)\,dr/r
\leq T^{1-\alpha/2}\mathfrak D_\alpha(\omega)<\infty$.
Define $\mathcal A(t):V\to V'$ by
\begin{equation}\label{eq:general-form}
\langle\mathcal A(t)w,v\rangle=\mathcal B_t(w,v)
=\int_\Gamma(a w_xv_x+b w_xv+d wv_x+cwv)\,dx.
\end{equation}
The model with a trial-function drift alone is obtained by setting $d=0$. The inclusion of both first-order terms ensures that the class of bilinear forms is invariant under transposition. For the backward adjoint equation, we introduce the reversed
transpose form
\begin{equation}\label{eq:reversed-form}
\widetilde{\mathcal B}_t(w,v)=\mathcal B_{T-t}(v,w).
\end{equation}
It has coefficients $(a,d,b,c)(\cdot,T-t)$ in the order $(a,b,d,c)$,
and satisfies \eqref{eq:coefficients}--\eqref{eq:weighted-dini}
with the same modulus $\omega$.

Choose $\mathcal V_c=\{\nu_1,\ldots,\nu_m\}\subseteq\mathcal V_F$ with distinct vertices and set
\begin{equation}\label{eq:vertex-input}
B:\mathbb R^m\longrightarrow V',\qquad
\langle Bq,v\rangle=\sum_{j=1}^m q_jv(\nu_j).
\end{equation}
The case without vertex inputs is understood as $B=0$. By continuity of vertex evaluation on $V$, we have
$|\langle Bq,v\rangle|\leq C|q|\|v\|_V$, and hence
$B\in\mathcal L(\mathbb R^m,V')$.
For $q\ne0$, $Bq\notin H$, since a nonzero linear
combination of point evaluations at distinct vertices
cannot be represented by an $L^2(\Gamma)$ function. 


For $a^0\in V$, $a^1\in H$, $F\in L^2(0,T;H)$ and
$u\in H^{s_\alpha}(0,T;\mathbb R^m)$, a weak solution is a function
\begin{equation}\label{eq:weak-class}
y\in L^2(0,T;V),\qquad \tilde y:=y-a^0-ta^1\in H_\alpha(0,T;V')
\end{equation}
satisfying
\begin{equation}\label{eq:weak-state}
\partial_t^\alpha\tilde y+\mathcal A(t)y=F+Bu
\quad\text{in }L^2(0,T;V').
\end{equation}
The spatial differential expression is
$-\partial_x(a y_x+dy)+b y_x+cy$ on each edge. The bilinear form is the
primary definition under \eqref{eq:coefficients} and  forward conormal
conditions are interpreted \hyperref[par:state-flux]{below}.

We first establish well-posedness and energy regularity estimates at the critical control exponent.

\begin{theorem}\label{thm:wellposed}
Under the graph hypotheses \hyperref[ass:graph]{(G)} and
\eqref{eq:coefficients}--\eqref{eq:weighted-dini}, problem
\eqref{eq:weak-state} has a unique solution in the full weak class
\eqref{eq:weak-class}. This solution satisfies
\begin{equation}\label{eq:state-estimate}
\begin{aligned}
&\|y\|_{H^1(0,T;H)}+\|y\|_{L^\infty(0,T;V)}
 +\|\partial_t^{\alpha-1}(y-a^0)\|_{L^\infty(0,T;H)}
 +\|y-a^0-ta^1\|_{H_\alpha(0,T;V')}\\
&\qquad\le C\bigl(
 \|a^0\|_V+\|a^1\|_H+\|F\|_{L^2(0,T;H)}
 +\|u\|_{H^{s_\alpha}(0,T;\mathbb R^m)}\bigr).
\end{aligned}
\end{equation}
The constant $C$ depends only on the fixed $\alpha,T$, graph, selected vertices, boundary partition, ellipticity bounds, the $L^\infty$ coefficient bounds and $\mathfrak D_\alpha(\omega)$. It is independent
of the data. 
\end{theorem}
The role of the time modulus of $b$ is explained in
Remark~\ref{rem:coefficient-regularity}. The above result includes degree-one control vertices and $\mathcal V_D=\varnothing$, without any restriction on
the total input or spatial mean. For every fixed problem and every nonzero fixed control direction,
the exponent $s_\alpha$ is optimal in the sense of
Theorem~\ref{thm:universal-sharpness}.

\paragraph{Natural flux interpretation.}\label{par:state-flux}
Under the coefficient assumptions \eqref{eq:coefficients}, the weak formulation does not require vertex traces of the individual coefficients. To interpret the associated natural flux conditions, fix a time at which the coefficient assumptions hold and define
\[
 D(A_H(t))=\{w\in V:\mathcal A(t)w\in H\},\qquad
 A_H(t)w=\mathcal A(t)w.
\]
For $w\in D(A_H(t))$, testing with edge-interior functions gives
\[
 (A_H(t)w)_i=-(q_w)_i'+b_iw_i'+c_iw_i,
 \qquad q_w=aw_x+dw.
\]
Since $A_H(t)w\in H$, it follows that
$(q_w)_i\in H^1(0,\ell_i)$. For any $w\in V$ with
$q_w\in\bigoplus_i H^1(0,\ell_i)$, edgewise integration by parts gives
\[
\begin{aligned}
\mathcal B_t(w,v)
&=(-q_w'+bw_x+cw,v)_H+
\sum_{v_j\in\mathcal V_F}v(v_j)
\sum_{i\in I(v_j)}o_{ij}(q_w)_i(v_j),
\qquad v\in V.
\end{aligned}
\]
For $w\in D(A_H(t))$, we have
$\mathcal B_t(w,v)=(A_H(t)w,v)_H$. Since the test values
at the free vertices can be chosen independently, we obtain
\begin{equation}\label{eq:state-conormal}
 \sum_{i\in I(v_j)}o_{ij}(q_w)_i(v_j)=0,
 \qquad v_j\in\mathcal V_F.
\end{equation}
Conversely, $w\in V$, edgewise $H^1$ regularity of $q_w$ and
\eqref{eq:state-conormal} characterize $D(A_H(t))$.

The regularity established in Theorem~\ref{thm:wellposed} does not, in general, ensure that $\partial_t^\alpha(y-a^0-ta^1)\in L^2(0,T;H)$ or that $y(t)\in D(A_H(t))$ for a.e. $t\in(0,T)$. For a vertex-controlled state, suppose that $\partial_t^\alpha(y-a^0-ta^1)(t)\in H$ at a time when the weak equation holds. Tests inside each edge give
$q_y=ay_x+dy\in\bigoplus_i H^1(0,\ell_i)$.
The same integration-by-parts identity, together with
\eqref{eq:vertex-input}, then yields
\begin{equation}\label{eq:controlled-flux}
 \sum_{i\in I(v_j)}o_{ij}(q_y)_i(v_j,t)
 =\begin{cases}
   u_k(t),&v_j=\nu_k,\\
   0,&v_j\in\mathcal V_F\setminus\mathcal V_c,
  \end{cases}
 \qquad v_j\in\mathcal V_F.
\end{equation}
At a controlled leaf this is $n(ay_x+dy)(\nu_k,t)=u_k(t)$,
where $n=-1$ at an initial endpoint and $n=1$ at a final endpoint. For $d=0$ it is Neumann flux control. A leaf in $\mathcal V_D$ cannot carry this input because its evaluation vanishes on $V$. Prescribing the state value at such a vertex would constitute a different control problem. These flux conditions in the strong sense require the stated additional regularity, whereas the weak formulation remains
meaningful without it.

\subsection{A uniform autonomous endpoint estimate}
We first consider the autonomous problem $\partial_t^\alpha y+Sy=Bu$ with homogeneous initial data, where $S$ is a time-independent positive symmetric operator defined below. 
We seek an estimate for this problem in $C([0,T];V)$ that is uniform with respect to the underlying symmetric form and its finite-dimensional restrictions to allow freezing in the nonautonomous problem.

We write
$E_{\alpha,\eta}(z)=\sum_{k\ge0}z^k/\Gamma(\alpha k+\eta)$.
The standard Mittag--Leffler estimate
\begin{equation}\label{eq:mittag-bound}
 |E_{\alpha,\eta}(-x)|\le \frac{C_{\alpha,\eta}}{1+x},
 \qquad x\ge0,\quad \eta>0,
\end{equation}
and the associated differentiation identities are recorded in
\cite[Lemmas~3.1--3.2]{SY}. The Laplace identity used below follows
from the defining series and analytic continuation.
Throughout the following analysis, $1<\alpha<2$ is fixed, and uniformity at $\alpha=1$ or $2$ is not asserted.

Consider any real symmetric bilinear form $\mathfrak s$ on $V$ with
\begin{equation}\label{eq:symmetric-bounds}
 c_0\|w\|_V^2\le\mathfrak s(w,w),\qquad
 |\mathfrak s(w,z)|\le c_1\|w\|_V\|z\|_V.
\end{equation}
Let $S$ be the positive self-adjoint realization of $\mathfrak s$ in $H$:
$D(S)=\{w\in V:\mathfrak s(w,\cdot)=(h,\cdot)_H\text{ for some }h\in H\}$,
with $Sw=h$. The underlying realization has a compact resolvent by the compact embedding $V\hookrightarrow H$, and satisfies
$D(S^{1/2})=V$ and $\|S^{1/2}w\|_H^2=\mathfrak s(w,w)$. The following arguments also
apply to the restriction of $\mathfrak s$ to any finite-dimensional subspace of $V$, with the inherited $H$ inner product. All constants in these estimates
are independent of that subspace. We complexify only when using the Fourier transform.

For a vertex source at $\nu$, the spectral coefficients are given by the eigenfunction traces $\phi_n(\nu)$, rather than an $\ell^2$ sequence of coefficients of an $H$-source. We first establish an upper bound for their cumulative squared mass.

\begin{lemma}\label{lem:vertex-spectral-mass}
Let $(\lambda_n,\phi_n)$ be the eigenpairs of $S$, with
$(\phi_n)$ forming an orthonormal basis of $H$. Then, for every vertex $\nu$,
\begin{equation}\label{eq:vertex-spectral-mass}
 \sum_{\lambda_n\le R}|\phi_n(\nu)|^2
 \le C_\Gamma c_0^{-1/2}R^{1/2},\qquad R>0,
\end{equation}
where $C_\Gamma=2+\max_i\ell_i^{-1}$ suffices.
The same bound holds for every finite-dimensional form restriction,
including when $\mathcal V_D=\varnothing$.
\end{lemma}

\begin{proof}
Choose an edge $e$ incident to $\nu$. Integrating the derivative of
$|w|^2$ on that edge and averaging the other evaluation point gives
\begin{equation}\label{eq:multiplicative-trace}
 |w(\nu)|^2
 \le \ell_e^{-1}\|w\|_{L^2(e)}^2
       +2\|w\|_{L^2(e)}\|w_x\|_{L^2(e)}
 \le C_\Gamma\|w\|_H\|w\|_V .
\end{equation}
This argument needs no Dirichlet vertex. If $P_R$ is the spectral
projection of $S$ onto eigenvalues at most $R$, then
$\|P_Rh\|_V\le c_0^{-1/2}R^{1/2}\|P_Rh\|_H$.
By the spectral expansion and Cauchy--Schwarz,
\[
 \sup_{\|h\|_H=1}|(P_Rh)(\nu)|^2
 =\sum_{\lambda_n\le R}|\phi_n(\nu)|^2
 \le C_\Gamma c_0^{-1/2}R^{1/2},
\]
where the last inequality follows from \eqref{eq:multiplicative-trace}
and $\|P_Rh\|_H\le\|h\|_H$.
\end{proof}
We now use the spectral-mass bound to estimate the zero-data solution of $\partial_t^\alpha y+Sy=Bu$ at the critical exponent. For $\lambda>0$, define
$K_\lambda(r)=r^{\alpha-1}E_{\alpha,\alpha}(-\lambda r^\alpha)$ for $r>0$. The operator-valued kernel $K_S(r)=r^{\alpha-1}E_{\alpha,\alpha}(-r^\alpha S)$ is defined by spectral calculus, with $K_S(r)\phi_n=K_{\lambda_n}(r)\phi_n$.

\begin{lemma}\label{lem:vertex-endpoint}
Let $S$ be the realization of a form satisfying
\eqref{eq:symmetric-bounds} and let $B$ be given by
\eqref{eq:vertex-input}. Then, for every
$u\in H^{s_\alpha}(0,T;\mathbb R^m)$,
\begin{equation}\label{eq:frozen-endpoint}
 \left\|\int_0^t K_S(t-s)Bu(s)\,ds\right\|_{C([0,T];V)}
 \leq C\|u\|_{H^{s_\alpha}(0,T;\mathbb R^m)}.
\end{equation}
The convolution with $Bu$ is understood spectrally and the constant $C$ is uniform over all forms satisfying
\eqref{eq:symmetric-bounds} with fixed $c_0,c_1$
and their finite-dimensional restrictions.
\end{lemma}

\begin{proof}
It suffices to consider a single controlled vertex $\nu$.
Put $b_n=\phi_n(\nu)$ and $r_n=\sqrt{\lambda_n}$.
The modal representation of the zero-data solution is
$y_n(t)=b_n\int_0^t K_{\lambda_n}(t-s)u(s)\,ds$,
where $y_n=(y,\phi_n)_H$. By \eqref{eq:symmetric-bounds},
$\|y(t)\|_V^2\asymp\sum_n r_n^2|y_n(t)|^2$.
The discrete measure
$\mathfrak m_0=\sum_n|b_n|^2\delta_{r_n}$,
where $\delta_{r_n}$ denotes the unit point mass at $r_n$,
satisfies $\mathfrak m_0((0,R])\leq CR$ by
Lemma~\ref{lem:vertex-spectral-mass}.
Integration by parts against this distribution function gives
\[
 \int_0^\infty\frac{s^{-1/2}}{r+s}\,d\mathfrak m_0(s)
 \leq C\int_0^\infty\frac{s^{-1/2}}{r+s}\,ds
 =C\pi r^{-1/2}.
\]
The boundary terms vanish at zero and infinity.
Omitting indices with $b_n=0$, the symmetric matrix
$M_{nk}=|b_nb_k|/(r_n+r_k)$ satisfies
\[
 \sum_k M_{nk}h_k
 =|b_n|\int_0^\infty\frac{s^{-1/2}}{r_n+s}\,
 d\mathfrak m_0(s)
 \leq Ch_n,
 \qquad h_n=|b_n|r_n^{-1/2}.
\]
Further, by symmetry, the weighted Schur test gives
\begin{equation}\label{eq:weighted-schur}
 \sum_{n,k}\frac{|b_nz_n b_kz_k|}{r_n+r_k}
 \leq C\sum_n|z_n|^2
\end{equation}
for every finitely supported sequence $z$.

Extend $K_\lambda$ by zero to $r\leq0$. Its Fourier transform is
$
 \widehat K_\lambda(\xi)
 =\bigl(\lambda+(i\xi)^\alpha\bigr)^{-1}
$.
Indeed, \eqref{eq:mittag-bound} gives $K_\lambda\in L^2(\mathbb R)$.
The Laplace identity, followed by the $L^2(\mathbb R)$ limit of
$e^{-\varepsilon r}K_\lambda(r)$ as $\varepsilon\downarrow0$,
gives the displayed Fourier identity. The principal branch is used, and
\[
 |\lambda+(i\xi)^\alpha|
 \geq \cos(\pi\alpha/4)(\lambda+|\xi|^\alpha).
\]
To estimate the weighted modal coefficients by duality in $\ell^2$, we
set $q_z=\sum_n r_nb_nz_nK_{\lambda_n}$ for finitely supported $z$.
It follows that
\begin{align}
 \|q_z\|_{H^{-s_\alpha}(\mathbb R)}^2
 &\leq C_\alpha\int_0^\infty \xi^{-2s_\alpha}
 \left(\sum_n\frac{r_n|b_nz_n|}{r_n^2+\xi^\alpha}\right)^2
 d\xi \notag\\
 &\leq C\sum_{n,k}\frac{|b_nz_n b_kz_k|}{r_n+r_k}
 \leq C\|z\|_{\ell^2}^2. \label{eq:dual-endpoint}
\end{align}
The choice $s_\alpha=(2-\alpha)/4$ is crucial here, since
$-2s_\alpha=\alpha/2-1$. Thus the substitution $x=\xi^{\alpha/2}$
gives exactly $\xi^{-2s_\alpha}d\xi=(2/\alpha)\,dx$, and
\[
 \int_0^\infty
 \frac{r_nr_k}{(r_n^2+x^2)(r_k^2+x^2)}\,dx
 =\frac{\pi}{2(r_n+r_k)}.
\]
Since $s_\alpha<1/2$, zero extension maps $H^{s_\alpha}(0,T)$
boundedly into $H^{s_\alpha}(\mathbb R)$. Denote the extension by
$\widetilde u$.
For finitely supported $z$, the modal formula gives
$\sum_n r_ny_n(t)z_n=\langle q_z(t-\cdot),\widetilde u\rangle$,
where the pairing is between $H^{-s_\alpha}(\mathbb R)$ and
$H^{s_\alpha}(\mathbb R)$. By \eqref{eq:dual-endpoint},
\[
 \left|\sum_n r_ny_n(t)z_n\right|
 \leq C\|\widetilde u\|_{H^{s_\alpha}(\mathbb R)}
 \|z\|_{\ell^2}.
\]
Causality restricts this pairing to $0<s<t$.
Taking the supremum over finitely supported sequences with
$\|z\|_{\ell^2}\leq1$ and using \eqref{eq:symmetric-bounds}
gives the uniform bound in $V$. Moreover, transferring the
translation to $\widetilde u$ gives
\[
 \|y(t+h)-y(t)\|_V
 \leq C\|\widetilde u(t+h-\cdot)
 -\widetilde u(t-\cdot)\|_{H^{s_\alpha}(\mathbb R)}.
\]
Strong continuity of translations in $H^{s_\alpha}(\mathbb R)$
therefore yields $y\in C([0,T];V)$, with $y(0)=0$ by causality.
Summing the finitely many scalar estimates over the controlled
vertices completes the proof.
\end{proof}

\subsection{Proof of the nonautonomous theorem}

\begin{proof}[Proof of Theorem~\ref{thm:wellposed}]
We establish uniform Galerkin estimates by freezing the symmetric part at the observation time and treating the remaining terms as forcing. After passage to the limit, uniqueness in the full weak class follows
from existence for the reversed transpose form and fractional duality.

\medskip
\noindent\textit{1. Symmetric decomposition and frozen kernels.}
To apply Lemma~\ref{lem:vertex-endpoint}, we decompose
$\mathcal A(t)$ into a symmetric coercive part and a lower-order
part mapping $V$ into $H$. Choose
$\kappa=1+2\|d\|_{L^\infty((0,T)\times\Gamma)}^2/\sigma_0$
and set
\begin{align}
 \mathfrak s_t(w,v)
 =\int_\Gamma[a w_xv_x+d(wv_x+w_xv)+\kappa wv]\,dx,\quad L(t)w&=(b-d)w_x+(c-\kappa)w.\label{eq:symmetric-split}
\end{align}
Then $\mathcal A(t)=\mathcal S(t)+L(t)$, where
$\mathcal S(t):V\to V'$ is induced by $\mathfrak s_t$ and
$L(t):V\to H$ is uniformly bounded. Young's inequality
and \eqref{eq:time-modulus} give
\begin{equation}\label{eq:coercive-modulus}
\begin{gathered}
 \frac{\sigma_0}{2}\|w_x\|_H^2+\|w\|_H^2
 \leq \mathfrak s_t(w,w)\leq C\|w\|_V^2,\\
 \|\mathcal S(t)-\mathcal S(s)\|_{\mathcal L(V,V')}
 \leq C\omega(|t-s|).
\end{gathered}
\end{equation}
Thus \eqref{eq:symmetric-bounds} holds with
$c_0=\min\{\sigma_0/2,1\}$, independently of whether Dirichlet
vertices are present. The second bound uses only the moduli
of $a$ and $d$, without differentiating either coefficient.

For fixed $\tau\in[0,T]$, let $S_N(\tau)$ be the positive
self-adjoint realization of $\mathfrak s_\tau$ on $V_N$
with the inherited $H$ inner product, i.e.,
$(S_N(\tau)w,v)_H=\mathfrak s_\tau(w,v)$ for $w,v\in V_N$.
Write $S=S_N(\tau)$, with $H$-orthonormal eigenfunctions
$\phi_n$ and corresponding eigenvalues $\lambda_n$.
We identify $V_N'$ with $V_N$ via the $H$ pairing.
For $f=\sum_n f_n\phi_n$, the spectral norm equivalences are
\[
 \|f\|_H^2=\sum_n|f_n|^2,\qquad
 \|f\|_V^2\asymp\sum_n\lambda_n|f_n|^2,\qquad
 \|f\|_{V_N'}^2\asymp\sum_n\lambda_n^{-1}|f_n|^2.
\]
Here and below, $\asymp$ denotes two-sided bounds with uniform
constants. We use $\|M\|_{X\to Y}=\sup_{f\ne0}\|Mf\|_Y/\|f\|_X$ for the
operator norm. For a spectral multiplier
$M\phi_n=m(\lambda_n)\phi_n$, these equivalences give
\[
 \|M\|_{X\to Y}
 \leq C\sup_n
 \lambda_n^{(\theta_Y-\theta_X)/2}|m(\lambda_n)|,
\]
where $\theta_{V_N'}=-1$, $\theta_H=0$ and $\theta_{V_N}=1$.
In particular, by \eqref{eq:mittag-bound},
\begin{align*}
 \|K_S(r)\|_{H\to V_N}
 &\le C\sup_{\lambda>0}\frac{\lambda^{1/2}r^{\alpha-1}}{1+\lambda r^\alpha}
 \le Cr^{\alpha/2-1},\quad 
 \|K_S(r)\|_{V_N'\to V_N}
 \le C\sup_{\lambda>0}\frac{\lambda r^{\alpha-1}}{1+\lambda r^\alpha}
 \le Cr^{-1}.
\end{align*}
The last inequalities use $x=\lambda r^\alpha$ and boundedness of
$x^{1/2}/(1+x)$ and $x/(1+x)$. With
$R_S(r)=E_{\alpha,1}(-r^\alpha S)$ and
$K'_S(r)=r^{\alpha-2}E_{\alpha,\alpha-1}(-r^\alpha S)$, the same
calculation gives the following bounds, uniformly in $N,\tau$:
\begin{equation}\label{eq:frozen-kernel-bounds}
\begin{array}{ll}
\|K'_S(r)\|_{H\to H}\le Cr^{\alpha-2},&
\|K'_S(r)\|_{V_N'\to H}\le Cr^{\alpha/2-2},\\
\|R_S(r)\|_{H\to H}\le C,&
\|R_S(r)\|_{V_N'\to H}\le Cr^{-\alpha/2}.
\end{array}
\end{equation}
In the finite-dimensional estimates,
$H$ denotes $V_N$ equipped with its $H$ norm.
The same spectral argument gives these bounds for the full realization $S(\tau)$ of $\mathfrak s_\tau$, with $V_N,V_N'$ replaced by $V,V'$. Set $B_N=P_NB$, understood by dual projection as in
\eqref{eq:projection-dual}. The spectral-mass estimate also implies
\begin{equation}\label{eq:vertex-kernel}
 \|r^{\eta-1}E_{\alpha,\eta}(-r^\alpha S)B_N\|_{\mathbb R^m\to H}
 \leq C_\eta r^{\eta-1-\alpha/4},\qquad \eta>0.
\end{equation}
Indeed, for $M=r^{\eta-1}E_{\alpha,\eta}(-r^\alpha S)B_N$,
Parseval's identity and $(B_Ne_j,\phi_n)_H=\phi_n(\nu_j)$,
where $(e_j)_{j=1}^m$ is the standard basis of $\mathbb R^m$,
give
\[
 \|M\|_{\mathbb R^m\to H}^2
 \leq\|M\|_{\mathrm{HS}}^2
 =r^{2\eta-2}\sum_{n,j}
 |E_{\alpha,\eta}(-r^\alpha\lambda_n)|^2|\phi_n(\nu_j)|^2.
\]
Set $\mathfrak m=\sum_{n,j}|\phi_n(\nu_j)|^2\delta_{\lambda_n}$, then, in view of Lemma~\ref{lem:vertex-spectral-mass}, 
$\mathfrak m([0,R])\leq CR^{1/2}$. Splitting at $r^{-\alpha}$ and into dyadic bands, using \eqref{eq:mittag-bound}, yields
\[
\begin{aligned}
 \|M\|_{\mathrm{HS}}^2
 &\leq Cr^{2\eta-2}\left[
 \mathfrak m([0,r^{-\alpha}])+
 \sum_{k\geq0}2^{-2k}
 \mathfrak m((2^kr^{-\alpha},2^{k+1}r^{-\alpha}])\right]\\
 &\leq Cr^{2\eta-2-\alpha/2}
 \left(1+\sum_{k\geq0}2^{-3k/2}\right).
\end{aligned}
\]
Taking square roots proves \eqref{eq:vertex-kernel},
uniformly in $N$ and the frozen time.

\medskip
\noindent\textit{2. Galerkin construction and the frozen identity.}
Put $a^{j,N}=P_Na^j$ and $F_N=P_NF$, and solve
\begin{equation}\label{eq:galerkin}
\begin{gathered}
 (\partial_t^\alpha\tilde y_N,v)_H+\mathcal B_t(y_N,v)
   =(F_N,v)_H+\langle Bu,v\rangle,\qquad v\in V_N,\\
 \tilde y_N=y_N-a^{0,N}-ta^{1,N}\in H_\alpha(0,T;V_N).
\end{gathered}
\end{equation}
Writing $y_N=\sum_{k=1}^N W_k\Phi_k$, the Galerkin system
has matrix $(Z_N(t))_{jk}=\mathcal B_t(\Phi_k,\Phi_j)$
and right-hand side
$f_j=(F,\Phi_j)_H+\langle Bu,\Phi_j\rangle$.
Applying $J^\alpha=J_{0+}^\alpha$ gives the Volterra equation
$W=W_0+tW_1+J^\alpha f-Q_NW$, where
$Q_NW=J^\alpha(Z_NW)$ and $Z_N$ is bounded and measurable.
By positivity of the fractional integral kernel and its
semigroup property,
$|Q_N^kW|\leq\|Z_N\|_{L^\infty}^kJ^{k\alpha}|W|$.
Young's inequality therefore gives
\[
 \|Q_N^k\|_{\mathcal L(L^2(0,T;\mathbb R^N))}
 \leq
 \frac{\|Z_N\|_{L^\infty(0,T;\mathcal L(\mathbb R^N))}^k
 T^{k\alpha}}{\Gamma(k\alpha+1)}.
\]
Thus, the Neumann series for $(I+Q_N)^{-1}$ converges and
gives a unique finite-dimensional solution. Since $\alpha>1$,
$y_N\in H^1(0,T;V_N)$.

Initially take $F\in C_c^\infty(0,T;H)$ and
$u\in C_c^\infty(0,T;\mathbb R^m)$, without smoothing the
coefficients. For fixed $\tau$, rewrite \eqref{eq:galerkin} as
\[
 \partial_t^\alpha\tilde y_N+S_N(\tau)y_N
 =B_Nu+G_{\tau,N},
\]
where
\[
 G_{\tau,N}(s)=F_N(s)-P_NL(s)y_N(s)
              +(S_N(\tau)-S_N(s))y_N(s).
\]
Applying the Mittag--Leffler solution formula in the eigenbasis
of $S_N(\tau)$ gives, for $0\leq r\leq T$,
\begin{align}
 y_N(r)={}&R_{S_N(\tau)}(r)a^{0,N}
       +rE_{\alpha,2}(-r^\alpha S_N(\tau))a^{1,N}\notag\\
 &+\int_0^r K_{S_N(\tau)}(r-s)
               [B_Nu(s)+G_{\tau,N}(s)]\,ds.
 \label{eq:frozen-identity}
\end{align}
The parameter $\tau$ is fixed throughout \eqref{eq:frozen-identity}.
For the displacement estimate, we may immediately put $\tau=r=t$.
For the velocity estimates, we first differentiate in $r$ and then
set $\tau=r=t$, so that no derivative of the
time-dependent coefficients occurs. To justify this procedure, write
\[
 h_N=F_N+B_Nu-P_N\mathcal A(\cdot)y_N,\qquad
 y_N(r)=a^{0,N}+ra^{1,N}+J_{0+}^\alpha h_N(r).
\]
At fixed $N$, $y_N$ is continuous by its $H^1$ regularity and
$h_N$ is bounded for the smooth data under consideration.
Thus $y_N'=a^{1,N}+J_{0+}^{\alpha-1}h_N$ has a continuous
representative. For brevity, put $S=S_N(\tau)$ and
$f_{\tau,N}=B_Nu+G_{\tau,N}$. Since $K_S(0)=0$ and
$K'_S\in L^1(0,T;\mathcal L(V_N))$ for fixed $N$,
the convolution differentiation rule gives
\[
 \frac{d}{dr}(K_S*f_{\tau,N})(r)
 =(K'_S*f_{\tau,N})(r)
\]
for almost every $r$. The latter convolution is continuous by
translation continuity of the zero-extended $L^1$ kernel
and boundedness of $f_{\tau,N}$. Similarly,
$\partial_r^{\alpha-1}(y_N-a^{0,N})
=J_{0+}^1h_N+r^{2-\alpha}a^{1,N}/\Gamma(3-\alpha)$
has a continuous representative, as does the corresponding
convolution in Step~4. Hence both differentiated identities
hold pointwise, and we may set $\tau=r=t$ without a
parameter-dependent exceptional set.

\medskip
\noindent\textit{3. Displacement estimate.}
Write
\[
 \mathcal D=\|a^0\|_V+\|a^1\|_H+\|F\|_{L^2(0,T;H)}
             +\|u\|_{H^{s_\alpha}(0,T;\mathbb R^m)},\qquad
 Y_N(t)=\|y_N(t)\|_V.
\]
Set $\tau=r=t$ in \eqref{eq:frozen-identity}.
By \eqref{eq:mittag-bound} and the spectral norm equivalences,
the first initial term in \eqref{eq:frozen-identity}, with $\tau=r=t$, is bounded in $V$ by $C\|a^0\|_V$,
while the second satisfies
\[
 \|tE_{\alpha,2}(-t^\alpha S_N(t))a^{1,N}\|_V
 \leq C\sup_{\lambda>0}
 \frac{t\sqrt{\lambda}}{1+\lambda t^\alpha}\|a^1\|_H
 \leq Ct^{1-\alpha/2}\|a^1\|_H.
\]
Lemma~\ref{lem:vertex-endpoint} bounds the vertex term by
$C\|u\|_{H^{s_\alpha}(0,T;\mathbb R^m)}$.
For the distributed source, \eqref{eq:frozen-kernel-bounds}
and the Cauchy--Schwarz inequality give
\[
 \left\|\int_0^tK_{S_N(t)}(t-s)F_N(s)\,ds\right\|_V
 \leq C\|r^{\alpha/2-1}\|_{L^2(0,t)}
         \|F\|_{L^2(0,T;H)}
 \leq C\mathcal D,
\]
since $\alpha>1$.
For the two remaining terms in $G_{t,N}$, the bounds on $L$,
\eqref{eq:coercive-modulus} and \eqref{eq:frozen-kernel-bounds}
give the respective integrands
$C(t-s)^{\alpha/2-1}Y_N(s)$ and
$C\omega(t-s)(t-s)^{-1}Y_N(s)$.
With $k(r)=\omega(r)/r+r^{\alpha/2-1}\in L^1(0,T)$,
we obtain
\begin{equation}\label{eq:displacement-gronwall}
 Y_N(t)\leq C\mathcal D+C\int_0^t k(t-s)Y_N(s)\,ds.
\end{equation}
For $\rho>0$, \eqref{eq:weighted-dini} gives
\[
 \int_0^T e^{-\rho r}k(r)\,dr
 \leq C_\alpha\bigl(
 \mathfrak D_\alpha(\omega)\rho^{-(1-\alpha/2)}
 +\rho^{-\alpha/2}\bigr).
\]
Choose $\rho$ so that
$C\int_0^T e^{-\rho r}k(r)\,dr<1/2$.
With $M_N=\sup_{0\leq t\leq T}e^{-\rho t}Y_N(t)$,
multiplication by $e^{-\rho t}$ in
\eqref{eq:displacement-gronwall} gives
$M_N\leq C\mathcal D+M_N/2$. Hence
\begin{equation}\label{eq:displacement-bound}
 \|y_N\|_{L^\infty(0,T;V)}\leq C\mathcal D
\end{equation}
with $C$ independent of $N$.

\medskip
\noindent\textit{4. Ordinary and fractional velocities.}
For fixed $S=S_N(\tau)$, differentiation of
\eqref{eq:frozen-identity} gives
\[
\begin{aligned}
 y_N'(r)={}&-r^{\alpha-1}S
 E_{\alpha,\alpha}(-r^\alpha S)a^{0,N}
 +R_S(r)a^{1,N}+\int_0^r K'_S(r-s)[B_Nu(s)+G_{\tau,N}(s)]\,ds.
\end{aligned}
\]
By \eqref{eq:mittag-bound} and the spectral norm equivalences, the $H$ norm of the two initial terms above is bounded by
$C(r^{\alpha/2-1}\|a^0\|_V+\|a^1\|_H)$,
which belongs to $L^2(0,T)$. To estimate the vertex term, use
$H^{s_\alpha}(0,T;\mathbb R^m)=H_{s_\alpha}(0,T;\mathbb R^m)$
from \eqref{eq:domain-characterization} and write
\[
 u=J_{0+}^{s_\alpha}g,\qquad
 \|g\|_{L^2(0,T;\mathbb R^m)}
 \leq C\|u\|_{H^{s_\alpha}(0,T;\mathbb R^m)}.
\]
By associativity of convolution and the fractional-integral
identity for Mittag--Leffler functions, we obtain, with $S$ fixed,
\[
\begin{aligned}
 K'_S*B_Nu
 =(J_{0+}^{s_\alpha}K'_S)B_N*g=[r^{\alpha+s_\alpha-2}
 E_{\alpha,\alpha+s_\alpha-1}(-r^\alpha S)B_N]*g.
\end{aligned}
\]
By \eqref{eq:vertex-kernel}, the resulting kernel is bounded
in norm by
$Cr^{3\alpha/4+s_\alpha-2}=Cr^{(\alpha-3)/2}$,
which belongs to $L^1(0,T)$ for $\alpha>1$. After setting $\tau=r=t$, we obtain
\[
 \left\|\int_0^t K'_{S_N(t)}(t-s)B_Nu(s)\,ds\right\|_H
 \leq C\int_0^t(t-s)^{(\alpha-3)/2}|g(s)|\,ds.
\]
By \eqref{eq:frozen-kernel-bounds}, the definition of $G_{t,N}$
and \eqref{eq:coercive-modulus}, we further obtain
\[
\begin{aligned}
\left\|\int_0^t K'_{S_N(t)}(t-s)G_{t,N}(s)\,ds\right\|_H& \leq C\int_0^t(t-s)^{\alpha-2}\|F(s)\|_H\,ds\\
 &\quad+C\int_0^t\bigl[(t-s)^{\alpha-2}
       +\omega(t-s)(t-s)^{\alpha/2-2}\bigr]Y_N(s)\,ds.
\end{aligned}
\]
All these kernels are integrable by $\alpha>1$ and \eqref{eq:weighted-dini}. Young's inequality and \eqref{eq:displacement-bound} therefore give
\begin{equation}\label{eq:velocity-bound}
 \|y_N'\|_{L^2(0,T;H)}\leq C\mathcal D.
\end{equation}
For the fractional velocity, applying $\partial_r^{\alpha-1}$ to \eqref{eq:frozen-identity} after subtracting $a^{0,N}$, we get
\begin{align}
 \partial_r^{\alpha-1}[(R_S(r)-I)a^{0,N}]
   &=-rS E_{\alpha,2}(-r^\alpha S)a^{0,N},\notag\\
 \partial_r^{\alpha-1}[rE_{\alpha,2}(-r^\alpha S)a^{1,N}]
   &=r^{2-\alpha}E_{\alpha,3-\alpha}(-r^\alpha S)a^{1,N},
   \label{eq:initial-fractional-velocity}\\
 \partial_r^{\alpha-1}(K_S*f)&=R_S*f.\notag
\end{align}
These identities follow from the fractional-integral identities
for Mittag--Leffler functions. Consequently,
\[
\begin{aligned}
 \partial_r^{\alpha-1}(y_N-a^{0,N})(r)
 ={}&-rS E_{\alpha,2}(-r^\alpha S)a^{0,N}+r^{2-\alpha}E_{\alpha,3-\alpha}(-r^\alpha S)a^{1,N}\\
 &+\int_0^r R_S(r-s)[B_Nu(s)+G_{\tau,N}(s)]\,ds.
\end{aligned}
\]
By \eqref{eq:mittag-bound} and the spectral norm equivalences,
the $H$ norm of the two initial terms is bounded by
$C(r^{1-\alpha/2}\|a^0\|_V+r^{2-\alpha}\|a^1\|_H)$.
After setting $\tau=r=t$, \eqref{eq:vertex-kernel} with
$\eta=1$ gives
\[
 \left\|\int_0^t R_{S_N(t)}(t-s)B_Nu(s)\,ds\right\|_H
 \leq C\int_0^t(t-s)^{-\alpha/4}|u(s)|\,ds
 \leq C\|u\|_{L^2(0,T;\mathbb R^m)},
\]
because $r^{-\alpha/4}\in L^2(0,T)$ for $\alpha<2$.
By \eqref{eq:frozen-kernel-bounds}, the definition of $G_{t,N}$
and \eqref{eq:coercive-modulus}, we further obtain
\[
\begin{aligned}
 &\left\|\int_0^t R_{S_N(t)}(t-s)G_{t,N}(s)\,ds\right\|_H\leq C\int_0^t\|F(s)\|_H\,ds+C\int_0^t
 [1+\omega(t-s)(t-s)^{-\alpha/2}]Y_N(s)\,ds.
\end{aligned}
\]
Since
$\int_0^T\omega(r)r^{-\alpha/2}\,dr
\leq T^{2-\alpha}\mathfrak D_\alpha(\omega)$,
the preceding estimates and \eqref{eq:displacement-bound} yield
\begin{equation}\label{eq:fractional-velocity-bound}
 \|\partial_t^{\alpha-1}(y_N-a^{0,N})\|_{L^\infty(0,T;H)}
 \leq C\mathcal D.
\end{equation}
Finally, using $\tilde y_N=J_{0+}^\alpha h_N$ from Step~2
and testing \eqref{eq:galerkin} against $P_Nv$ for arbitrary
$v\in V$, we obtain, by $\|P_Nv\|_V\leq\|v\|_V$,
\[
\begin{aligned}
 \|\tilde y_N\|_{H_\alpha(0,T;V')}
 &=\|h_N\|_{L^2(0,T;V')}\\
 &\leq C\bigl(\|F\|_{L^2(0,T;H)}
 +\|u\|_{L^2(0,T;\mathbb R^m)}
 +\|y_N\|_{L^2(0,T;V)}\bigr)
 \leq C\mathcal D.
\end{aligned}
\]
Together with \eqref{eq:displacement-bound},
\eqref{eq:velocity-bound} and
\eqref{eq:fractional-velocity-bound}, this establishes all the
bounds in \eqref{eq:state-estimate}, uniformly in $N$.

\medskip
\noindent\textit{5. Density and passage to the limit.}
At each fixed $N$, linearity, finite-dimensional uniqueness
and the estimates for differences extend the bounds from
smooth $F,u$ to all $F\in L^2(0,T;H)$ and
$u\in H^{s_\alpha}(0,T;\mathbb R^m)$.
Here $C_c^\infty(0,T;\mathbb R^m)$ is dense in
$H^{s_\alpha}(0,T;\mathbb R^m)$ because $s_\alpha<1/2$.

The uniform bounds give, after extraction,
$y_N\rightharpoonup y$ in $H^1(0,T;H)$,
$y_N\rightharpoonup^\ast y$ in $L^\infty(0,T;V)$, and
$h_N\rightharpoonup h$ in $L^2(0,T;V')$.
Since $\tilde y_N=J_{0+}^\alpha h_N$,
boundedness of $J_{0+}^\alpha$ on $L^2(0,T;V')$
and strong convergence of the projected initial data give
\[
 y-a^0-ta^1=J_{0+}^\alpha h
 \quad\text{in }L^2(0,T;V').
\]
Consequently, $y-a^0-ta^1\in H_\alpha(0,T;V')$ and
$h=\partial_t^\alpha(y-a^0-ta^1)$.
For arbitrary $v\in L^2(0,T;V)$, test \eqref{eq:galerkin} with $P_Nv$ and integrate in time. Lemma~\ref{lem:projections} gives $P_Nv\to v$ strongly in $L^2(0,T;V)$, so boundedness of the forms and the weak convergences give
\[
 \int_0^T\bigl[\langle h,v\rangle+\mathcal B_t(y,v)\bigr]dt
 =\int_0^T\bigl[(F,v)_H+\langle Bu,v\rangle\bigr]dt.
\]
Since $v$ is arbitrary, this yields \eqref{eq:weak-state}
in $L^2(0,T;V')$. To identify the weak-star limit of the fractional velocities, we use
\[
 \partial_t^{\alpha-1}(y_N-a^{0,N})
   =J_{0+}^1h_N+
       \frac{t^{2-\alpha}}{\Gamma(3-\alpha)}a^{1,N}.
\]
The right-hand side converges weakly in $L^2(0,T;V')$ to
$J_{0+}^1h+t^{2-\alpha}a^1/\Gamma(3-\alpha)
=\partial_t^{\alpha-1}(y-a^0)$, which identifies the
weak-star limit in $L^\infty(0,T;H)$.
Lower semicontinuity yields \eqref{eq:state-estimate}, which establish the existence for the entire form class.

\medskip
\noindent\textit{6. Uniqueness in the full weak class.}
The difference $z$ of two weak solutions belongs to
$L^2(0,T;V)\cap H_\alpha(0,T;V')$ and satisfies
$\partial_t^\alpha z+\mathcal A(t)z=0$.
Since the reversed transpose form \eqref{eq:reversed-form}
satisfies the same coefficient assumptions, the existence
result established above applies to
\[
 \partial_t^\alpha q+\mathcal A(T-t)^*q=\mathcal R_Tz
\]
with zero initial data and zero vertex input.
Setting $p=\mathcal R_Tq$, we obtain
$p\in L^2(0,T;V)\cap H_{\alpha,T}(0,T;V')$ satisfying
$
 \partial_{T-}^\alpha p+\mathcal A(t)^*p=z,
$
where $\langle\mathcal A(t)^*p,v\rangle
=\mathcal B_t(v,p)$ for $p,v\in V$.
Lemma~\ref{lem:duality} then yields
\[
\begin{aligned}
 \|z\|_{L^2(0,T;H)}^2
 &=\int_0^T[\langle\partial_{T-}^\alpha p,z\rangle+
\mathcal B_t(z,p)]\,dt=\int_0^T[\langle\partial_t^\alpha z,p\rangle+\mathcal B_t(z,p)]\,dt=0.
\end{aligned}
\]
Hence $z=0$, proving uniqueness in the full weak class.
Only adjoint existence was used, without presupposing uniqueness
or energy regularity of the difference.
\end{proof}
\begin{remark}\label{rem:initial-traces}
The residual condition in \eqref{eq:weak-class} always gives
$y(0)=a^0$. The interpretation of the initial velocity $a^1$
depends on $\alpha$.
For $3/2<\alpha<2$, $y_t-a^1$ has a continuous
$V'$-valued representative with zero initial trace, and hence
$y_t(0)=a^1$ in $V'$. At $\alpha=3/2$, the condition is
\[
 y_t-a^1\in H_{1/2}(0,T;V'),\qquad
 \int_0^T\frac{\|y_t(t)-a^1\|_{V'}^2}{t}\,dt<\infty,
\]
which is the corresponding weighted zero-trace condition.
For $1<\alpha<3/2$, $t\in H_\alpha(0,T)$, so the residual
condition alone does not prescribe a velocity trace.
In this range, the datum $a^1$ enters the equation through
an additional source term, and the equation can equivalently
be written as
\[
 \partial_t^\alpha(y-a^0)+\mathcal A(t)y
 =F+Bu+\frac{t^{1-\alpha}}{\Gamma(2-\alpha)}a^1,
 \qquad y-a^0\in H_\alpha(0,T;V').
\]
The additional source belongs to $L^2(0,T;H)$ since
$\alpha<3/2$. Thus no classical velocity trace is asserted
where the energy solution does not supply one.
\end{remark}
The next remark distinguishes sufficient coefficient regularity from sharp control regularity.

\begin{remark}\label{rem:coefficient-regularity}
No time derivative of any coefficient is used.
The symmetric decomposition requires only the time moduli
of $a$ and $d$, while forward existence requires only
boundedness of $b$ and $c$. The time modulus of $b$ ensures
invariance of the form class under transposition, which is
used in the uniqueness and optimality arguments.
A common H\"older modulus $\omega(r)=Cr^\beta$ satisfies
\eqref{eq:weighted-dini} whenever $\beta>1-\alpha/2$.
At the critical power, a sufficient logarithmic improvement is
\[
 \omega(r)\leq
 \frac{Cr^{1-\alpha/2}}{[\log(eT/r)]^{1+\gamma}},
 \qquad 0<r\leq T,\quad\gamma>0.
\]
The weighted Dini condition is sufficient for the energy
estimate \eqref{eq:state-estimate}. The present argument does
not establish its necessity or an optimal threshold for
coefficient time regularity.
\end{remark}

\subsection{Sharpness for every fixed nonautonomous problem}
\label{sec:universal-sharpness}

The upper estimate alone does not exclude a smaller Sobolev exponent. We now fix the graph, coefficients and a nonzero direction $q$ and construct short inputs of the form $qf(t)$ near $T$. A matching lower spectral-mass bound is needed to account for possible cancellations between the traces at distinct controlled vertices.

\begin{lemma}\label{lem:directional-spectral-mass}
Let $S$ be the full realization in $H$ of a symmetric form satisfying
\eqref{eq:symmetric-bounds}, and let $\nu_1,\ldots,\nu_m$ be the
distinct free vertices in \eqref{eq:vertex-input}. For $q\in\mathbb R^m$,
define
\[
 b_n(q)=\sum_{j=1}^m q_j\phi_n(\nu_j),\qquad
 \mathfrak m_q=\sum_{n\ge1}|b_n(q)|^2\delta_{\lambda_n},
\]
where $(\lambda_n,\phi_n)$ is an $H$-orthonormal eigenbasis of $S$.
There are $c,C,R_0>0$, depending only on the graph, the selected
vertices and the form bounds, such that, for every $q$ and $R\ge R_0$,
\begin{equation}\label{eq:directional-spectral-mass}
 c|q|^2R^{1/2}\le\mathfrak m_q([0,R])\le C|q|^2R^{1/2},
 \qquad
 \int_{(0,R]}\lambda\,d\mathfrak m_q(\lambda)\ge c|q|^2R^{3/2}.
\end{equation}
The constants are uniform in $q$. No lower bound for arbitrary
finite-dimensional form restrictions is asserted.
\end{lemma}
\begin{proof}
By the Cauchy--Schwarz inequality and
Lemma~\ref{lem:vertex-spectral-mass}, we have
\[
 \mathfrak m_q([0,R])
 \leq |q|^2\sum_{j=1}^m\sum_{\lambda_n\leq R}
 |\phi_n(\nu_j)|^2
 \leq C|q|^2R^{1/2},\qquad R>0.
\]
Assume $q\ne0$. For
$0<\varsigma\leq\min\{1,\frac13\min_i\ell_i\}$,
let $\chi_{j,\varsigma}$ equal one at $\nu_j$, decrease linearly
to zero over distance $\varsigma$ on each incident edge, and
vanish elsewhere. These functions belong to $V$ and have
disjoint supports up to sets of measure zero. By their construction,
$v_\varsigma=\sum_j q_j\chi_{j,\varsigma}$ satisfies
\[
 \langle Bq,v_\varsigma\rangle=|q|^2,\qquad
 \|v_\varsigma\|_H^2\leq C\varsigma|q|^2,\qquad
 \|v_\varsigma\|_V^2\leq C\varsigma^{-1}|q|^2.
\]
The spectral representation of the form resolvent and the
Cauchy--Schwarz inequality in the inner product
$\mathfrak s(\cdot,\cdot)+\tau(\cdot,\cdot)_H$ give
\[
 \int_0^\infty\frac{d\mathfrak m_q(\lambda)}{\lambda+\tau}
 =\langle Bq,(S+\tau I)^{-1}Bq\rangle
 =\sup_{v\in V\setminus\{0\}}
 \frac{|\langle Bq,v\rangle|^2}
 {\mathfrak s(v,v)+\tau\|v\|_H^2}.
\]
Taking $v=v_\varsigma$ and using \eqref{eq:symmetric-bounds},
we obtain
\[
 \int_0^\infty\frac{d\mathfrak m_q(\lambda)}{\lambda+\tau}
 \geq\frac{c|q|^2}{\varsigma^{-1}+\tau\varsigma}.
\]
Choosing $\varsigma=\tau^{-1/2}$ gives a lower bound
$c_*|q|^2\tau^{-1/2}$ for all sufficiently large
$\tau\geq\tau_0$, with constants independent of $q$.
On the other hand, integration by parts and the upper mass
bound give
\[
 \int_{(\Lambda\tau,\infty)}
 \frac{d\mathfrak m_q(\lambda)}{\lambda+\tau}
 \leq\int_{(\Lambda\tau,\infty)}
 \frac{d\mathfrak m_q(\lambda)}{\lambda}
 \leq\frac{2C|q|^2}{\sqrt{\Lambda\tau}}.
\]
Choose a fixed $\Lambda\geq1$ so that
$2C/\sqrt{\Lambda}\leq c_*/2$.
Since the remaining integral is at most
$\mathfrak m_q([0,\Lambda\tau])/\tau$, we obtain
$\mathfrak m_q([0,\Lambda\tau])
\geq(c_*/2)|q|^2\sqrt{\tau}$.
Putting $R=\Lambda\tau$ proves the lower mass bound for
$R\geq R_0$.

Finally, choose a fixed $\theta\in(0,1)$ sufficiently small
that the upper bound at $\theta R$ is at most half the lower
bound at $R$. Then
\[
 \int_{(0,R]}\lambda\,d\mathfrak m_q(\lambda)
 \geq\theta R\,\mathfrak m_q((\theta R,R])
 \geq c|q|^2R^{3/2}.
\]
This shows that signed combinations of distinct vertex inputs
cannot eliminate their cumulative high-frequency spectral mass.
\end{proof}
We use terminal values in the following precise sense.
Every $y\in H^1(0,T;H)\cap L^\infty(0,T;V)$ has a canonical representative in $C([0,T];V_{\mathrm w})$, where $V_{\mathrm w}$ denotes $V$ equipped with its weak topology, and
\begin{equation}\label{eq:terminal-essential-bound}
 \|y(t)\|_V\leq\|y\|_{L^\infty(0,T;V)},\qquad 0\leq t\leq T.
\end{equation}
Indeed, consider the representative of $y$ in $C([0,T];H)$ and approach any $t\in[0,T]$ through times where the essential $V$ bound holds. Weak compactness in $V$ and continuity in $H$
identify every weak limit with $y(t)$ and give
\eqref{eq:terminal-essential-bound} by weak lower semicontinuity. Applying the same argument to arbitrary convergent sequences of times proves weak continuity in $V$.

The two-sided spectral estimate now yields the sharpness of the energy bound for each fixed problem and each nonzero control direction.

\begin{theorem}\label{thm:universal-sharpness}
Fix a graph satisfying \hyperref[ass:graph]{(G)}, a boundary partition,
and coefficients satisfying \eqref{eq:coefficients}--\eqref{eq:weighted-dini},
with $m\ge1$ controlled vertices. 
For $q\in\mathbb R^m\setminus\{0\}$ and
$f\in H^{s_\alpha}(0,T)$, let $y_{q,f}$ solve \eqref{eq:weak-state} with
$a^0=a^1=F=0$ and $u=qf$. Then
\[
 \|y_{q,f}\|_{L^\infty(0,T;V)}
 \le C|q|\|f\|_{H^{s_\alpha}(0,T)}.
\]
For every $0\le s\le s_\alpha$ there are
$f_\varepsilon\in C_c^\infty(0,T)$ such that
\begin{equation}\label{eq:vertex-sharpness-divergence}
 \sup_{0<\varepsilon<\varepsilon_0}
       \|f_\varepsilon\|_{H^s(0,T)}<\infty,
 \qquad
 \|y_{q,f_\varepsilon}(T)\|_V
       \ge c|q|\varepsilon^{s-s_\alpha}.
\end{equation}
The constants $c,\varepsilon_0>0$ may be chosen independently of $q$.
At $s=s_\alpha$, these pulses converge weakly to zero in
$H^{s_\alpha}(0,T)$. Consequently, for each fixed $q\ne0$ and
$s\ge0$, a uniform estimate
$\|y_{q,f}\|_{L^\infty(0,T;V)}\le C_q\|f\|_{H^s(0,T)}$
for all smooth compactly supported $f$ holds if and only if
$s\ge s_\alpha$.
\end{theorem}

\begin{proof}
The upper bound follows from Theorem~\ref{thm:wellposed},
and the embedding $H^s(0,T)\hookrightarrow H^{s_\alpha}(0,T)$ proves sufficiency for $s\geq s_\alpha$. To establish sharpness, choose a nonzero function
$0\leq\psi\in C_c^\infty(0,1)$ and construct the terminal pulses
\[
 f_\varepsilon(t)=\varepsilon^{s-1/2}
 \psi((T-t)/\varepsilon),\qquad
 0<\varepsilon<\min\{T,1\}.
\]
Scaling the zero extension of $f_\varepsilon$ on $\mathbb R$ gives
\begin{equation}\label{eq:universal-pulse-scaling}
 \|f_\varepsilon\|_{H^s(0,T)}\leq C,\qquad
 \|f_\varepsilon\|_{H^{s_\alpha}(0,T)}
 \leq C\varepsilon^{s-s_\alpha},\qquad
 \|f_\varepsilon\|_{L^2(0,T)}
 =\varepsilon^s\|\psi\|_{L^2(0,1)}.
\end{equation}
Indeed, for $0<\theta<1$, the squared Gagliardo seminorm of
the zero extension scales as
$\varepsilon^{2(s-\theta)}[\psi]_{H^\theta(\mathbb R)}^2$,
while its squared $L^2$ norm scales as $\varepsilon^{2s}$.
At $s=s_\alpha>0$, boundedness in $H^{s_\alpha}(0,T)$
and strong convergence to zero in $L^2(0,T)$ imply weak
convergence to zero in $H^{s_\alpha}(0,T)$.

Write $y_\varepsilon=y_{q,f_\varepsilon}$ and freeze the symmetric form \eqref{eq:symmetric-split} at $T$. Let $S$ be its positive
self-adjoint realization, with eigenvalues $\lambda_n$ and
$H$-orthonormal eigenfunctions $\phi_n$, and put
$b_n(q)=\langle Bq,\phi_n\rangle$.
The weak equation can then be written as
\[
 \partial_t^\alpha y_\varepsilon+\mathcal S(T)y_\varepsilon
 =Bqf_\varepsilon+g_\varepsilon,\qquad
 g_\varepsilon(t)=
 [\mathcal S(T)-\mathcal S(t)]y_\varepsilon(t)
 -L(t)y_\varepsilon(t).
\]
Here $g_\varepsilon\in L^2(0,T;V')$. Testing with $\phi_n$
gives the scalar zero-data convolution formula.
Since $\|K_S(r)\|_{V'\to V'}\leq Cr^{\alpha-1}$ belongs to
$L^2(0,T)$, continuity of translations of the zero-extended
kernel and the Cauchy--Schwarz inequality yield continuity
of the convolution in $V'$. Thus, at the terminal value,
\begin{equation}\label{eq:terminal-frozen-decomposition}
\begin{split}
 y_\varepsilon(T)&=z_\varepsilon(T)+e_\varepsilon,\\
 z_\varepsilon(T)&=\int_0^T K_S(T-t)Bqf_\varepsilon(t)\,dt,
 \qquad
 e_\varepsilon=\int_0^T K_S(T-t)g_\varepsilon(t)\,dt.
\end{split}
\end{equation}
The above identity initially holds in $V'$.
The vertex contribution belongs to $V$ by
Lemma~\ref{lem:vertex-endpoint}, while
\eqref{eq:frozen-kernel-bounds}, \eqref{eq:coercive-modulus}
and $\int_0^T\omega(r)\,dr/r<\infty$ ensure that the
remainder is a Bochner integral in $V$.

By the change of variables $r=(T-t)/\varepsilon$,
the frozen modal coefficients are
\[
 (z_\varepsilon(T),\phi_n)_H
 =b_n(q)\varepsilon^{s+\alpha-1/2}
 \int_0^1 r^{\alpha-1}
 E_{\alpha,\alpha}(-\lambda_n\varepsilon^\alpha r^\alpha)
 \psi(r)\,dr.
\]
Since $E_{\alpha,\alpha}(0)=1/\Gamma(\alpha)>0$,
choose $\eta_*>0$ such that
$E_{\alpha,\alpha}(-x)\geq1/(2\Gamma(\alpha))$
for $0\leq x\leq\eta_*$, and set
$R_\varepsilon=\eta_*\varepsilon^{-\alpha}$.
For $\lambda_n\leq R_\varepsilon$, the nonnegativity of $\psi$
gives
\[
 |(z_\varepsilon(T),\phi_n)_H|
 \geq c|b_n(q)|\varepsilon^{s+\alpha-1/2}.
\]
The square-root norm equivalence and
Lemma~\ref{lem:directional-spectral-mass}, applied to
$\mathfrak m_q=\sum_n|b_n(q)|^2\delta_{\lambda_n}$, yield
\begin{align*}
 \|z_\varepsilon(T)\|_V^2
 &\geq c\varepsilon^{2s+2\alpha-1}
 \int_{(0,R_\varepsilon]}\lambda\,d\mathfrak m_q(\lambda)\\
 &\geq c|q|^2\varepsilon^{2s+2\alpha-1}
 R_\varepsilon^{3/2}\geq c|q|^2\varepsilon^{2(s-s_\alpha)}
\end{align*}
for sufficiently small $\varepsilon$. Consequently,
\[
 \|z_\varepsilon(T)\|_V
 \geq c|q|\varepsilon^{s-s_\alpha}.
\]

To estimate the remainder, note that the pulse vanishes on $(0,T_0)$, where $T_0=T-\varepsilon$. By causality of the fractional integral,
$(J_{0+}^\alpha h)|_{(0,T_0)}
=J_{0+}^\alpha(h|_{(0,T_0)})$,
where the latter integral is taken on $(0,T_0)$.
Thus, the restricted equation has the required fractional domain and zero data. Uniqueness in
Theorem~\ref{thm:wellposed} on this interval gives
$y_\varepsilon=0$ on $(0,T_0)$.
Consequently, by \eqref{eq:frozen-kernel-bounds},
\eqref{eq:coercive-modulus}, the upper energy estimate and
\eqref{eq:universal-pulse-scaling}, one gets
\begin{align}
 \|e_\varepsilon\|_V
 &\leq C\int_0^\varepsilon
 \left(\frac{\omega(r)}r+r^{\alpha/2-1}\right)
 \|y_\varepsilon(T-r)\|_V\,dr\notag\\
 &\leq C\left(\int_0^\varepsilon\frac{\omega(r)}r\,dr
 +\varepsilon^{\alpha/2}\right)
 |q|\varepsilon^{s-s_\alpha}.
 \label{eq:terminal-freezing-error}
\end{align}
The parenthesized factor tends to zero by
\eqref{eq:weighted-dini}, and hence
$\|e_\varepsilon\|_V=o(|q|\varepsilon^{s-s_\alpha})$.
The triangle inequality therefore gives
\[
 \|y_\varepsilon(T)\|_V
 \geq\|z_\varepsilon(T)\|_V-\|e_\varepsilon\|_V
 \geq c|q|\varepsilon^{s-s_\alpha}
\]
for sufficiently small $\varepsilon$, proving
\eqref{eq:vertex-sharpness-divergence}.
Finally, \eqref{eq:terminal-essential-bound} transfers this
lower bound to the essential $L^\infty(0,T;V)$ norm.
For $s<s_\alpha$, this bound diverges as $\varepsilon\downarrow0$, proving necessity for the fixed problem and control direction.
\end{proof}

\subsection{Compactness of the terminal displacement map}
The endpoint pulses also distinguish boundedness from compactness. At the critical exponent, these controls converge weakly to zero, while their terminal energy norms do not tend to zero.

Set $a^0=a^1=F=0$ and write $y_u$ for the solution with vertex input $u$. Using the representative in \eqref{eq:terminal-essential-bound},
define the terminal displacement map and its restriction to a fixed
input direction by
\begin{equation}\label{eq:terminal-displacement-map}
 \mathcal E_Tu=y_u(T),\qquad
 \mathcal E_{T,q}f=\mathcal E_T(qf),\quad q\in\mathbb R^m.
\end{equation}
\begin{corollary}\label{cor:terminal-compactness}
Assume the hypotheses of Theorem~\ref{thm:wellposed} and $m\ge1$. The map
\[
 \mathcal E_T:H^{s_\alpha}(0,T;\mathbb R^m)\longrightarrow V
\]
is bounded and noncompact. More precisely, for every fixed
$q\in\mathbb R^m\setminus\{0\}$, the map
$\mathcal E_{T,q}:H^{s_\alpha}(0,T)\to V$ is noncompact.
For every $s>s_\alpha$, the restriction
$\mathcal E_T:H^s(0,T;\mathbb R^m)\to V$ is compact.
At the critical exponent,
$\mathcal E_T:H^{s_\alpha}(0,T;\mathbb R^m)\to H$ is also compact.
\end{corollary}
\begin{proof}
Boundedness follows from Theorem~\ref{thm:wellposed} and
\eqref{eq:terminal-essential-bound}. For each $q\ne0$,
Theorem~\ref{thm:universal-sharpness} at $s=s_\alpha$ supplies
$f_\varepsilon\rightharpoonup0$ in $H^{s_\alpha}(0,T)$ with
$\liminf_{\varepsilon\downarrow0}
\|\mathcal E_{T,q}f_\varepsilon\|_V>0$.
This contradicts compactness of the linear map $\mathcal E_{T,q}$,
and hence $\mathcal E_T$ is also noncompact.

For $s>s_\alpha$, compactness follows by composing the compact
embedding
$H^s(0,T;\mathbb R^m)\hookrightarrow
H^{s_\alpha}(0,T;\mathbb R^m)$
with the bounded map $\mathcal E_T$ at the critical exponent.
Similarly, composing $\mathcal E_T$ with the compact embedding
$V\hookrightarrow H$ proves compactness into $H$ at the critical
exponent.
\end{proof}

For example, on an all-Neumann interval with $a=1$ and $b=c=d=0$,
the balanced direction $q=(1,-1)$ at the two endpoints satisfies
$\langle Bq,1\rangle=0$ and therefore does not force the constant
mode. Its terminal map is nevertheless noncompact in the full
$H^1$ norm at the critical exponent $s_\alpha$.

\subsection{Terminal freezing and failure of exact reachability}
\label{sec:terminal-reachability}
Exact terminal displacement reachability means that every $w\in V$ is attained as $y_u(T)$ from zero data. While compactness of the terminal map rules out surjectivity for $s>s_\alpha$, the noncompactness at the critical exponent requires a different argument. To this end, we compare the terminal map with its
symmetric counterpart frozen at $T$.

Put $Q=H^{s_\alpha}(0,T;\mathbb R^m)$ and retain the zero initial
data and zero distributed forcing used in
\eqref{eq:terminal-displacement-map}. Let $S$ be the positive
self-adjoint realization of $\mathfrak s_T$ from
\eqref{eq:symmetric-split}. Define the frozen terminal map by
\[
 \mathcal E_T^S u=\int_0^T K_S(T-t)Bu(t)\,dt,
 \qquad K_S(r)=r^{\alpha-1}E_{\alpha,\alpha}(-r^\alpha S),
\]
with the vertex convolution understood as in
Lemma~\ref{lem:vertex-endpoint}.
\begin{proposition}\label{prop:compact-freezing}
Under the hypotheses of Theorem~\ref{thm:wellposed}, with $m\ge1$,
the terminal map admits the decomposition
\begin{equation}\label{eq:compact-terminal-decomposition}
 \mathcal E_T=\mathcal E_T^S+\mathcal C_T,
 \qquad \mathcal C_T:Q\longrightarrow V\quad\text{compact}.
\end{equation}
\end{proposition}

\begin{proof}
For arbitrary $u\in Q$, let $y_u$ be the corresponding weak
solution and put
\[
 g_u(t)=[\mathcal S(T)-\mathcal S(t)]y_u(t)-L(t)y_u(t).
\]
The equation becomes
$\partial_t^\alpha y_u+\mathcal S(T)y_u=Bu+g_u$
in $L^2(0,T;V')$, with $y_u\in H_\alpha(0,T;V')$ and
$g_u\in L^2(0,T;V')$.
Arguing as in the derivation of
\eqref{eq:terminal-frozen-decomposition}, the spectral
representation at the terminal time gives
\eqref{eq:compact-terminal-decomposition} initially in $V'$,
where
\begin{equation}\label{eq:terminal-remainder-formula}
 \mathcal C_Tu=\int_0^T K_S(r)g_u(T-r)\,dr.
\end{equation}
By \eqref{eq:frozen-kernel-bounds} and
\eqref{eq:coercive-modulus}, and using the boundedness of
$L(t):V\to H$, we obtain
\[
 \|K_S(r)g_u(T-r)\|_V
 \leq C\left(\frac{\omega(r)}r+r^{\alpha/2-1}\right)
 \|y_u(T-r)\|_V.
\]
The weighted Dini condition further implies that
\begin{equation}\label{eq:terminal-dini-tail}
 \int_0^\delta\frac{\omega(r)}r\,dr
 \leq\delta^{1-\alpha/2}
 \int_0^\delta\omega(r)r^{\alpha/2-2}\,dr
 \longrightarrow0\qquad(\delta\downarrow0).
\end{equation}
Thus the remainder is a Bochner integral in $V$.
Since the frozen vertex contribution belongs to $V$ by
Lemma~\ref{lem:vertex-endpoint}, the terminal identity
holds in $V$ for every $u\in Q$.

For $\delta\in(0,T)$, define
\[
 \mathcal C_T^\delta u=\int_\delta^T K_S(r)g_u(T-r)\,dr.
\]
The preceding integrand estimate and
Theorem~\ref{thm:wellposed} yield
\begin{equation}\label{eq:compact-remainder-small-time}
 \|\mathcal C_T-\mathcal C_T^\delta\|_{\mathcal L(Q,V)}
 \leq C\left(\int_0^\delta\frac{\omega(r)}r\,dr
 +\delta^{\alpha/2}\right)
 \longrightarrow0.
\end{equation}
To establish compactness of $\mathcal C_T^\delta$, we need a sharper decay estimate than \eqref{eq:mittag-bound} to retain spectral decay in the operator norm from $V'$ to $V$. Specifically,
\begin{equation}\label{eq:mittag-alpha-alpha-decay}
 |E_{\alpha,\alpha}(-x)|\leq\frac{C_\alpha}{(1+x)^2},
 \qquad x\geq0.
\end{equation}
Indeed, the defining series gives
$E_{\alpha,\alpha}(z)=\alpha E'_{\alpha,1}(z)$.
Choose $\pi\alpha/2<\vartheta_0<\vartheta_1<\pi$.
The sectorial estimate in \cite[Lemma~3.1]{SY} gives
$|E_{\alpha,1}(\zeta)|\leq C/(1+|\zeta|)$ for
$|\arg\zeta|\geq\vartheta_0$. If $|\arg z|\geq\vartheta_1$,
a disk of radius $c|z|$ about $z$ remains in this decay
sector and satisfies $|\zeta|\asymp|z|$ for sufficiently small fixed $c>0$. Cauchy's estimate therefore gives $|E'_{\alpha,1}(z)|\leq C|z|^{-2}$ for $|z|\geq1$. Boundedness on the remaining compact set yields
\[
 |E_{\alpha,\alpha}(z)|\leq C(1+|z|)^{-2},
 \qquad |\arg z|\geq\vartheta_1.
\]
This includes the negative real axis and proves
\eqref{eq:mittag-alpha-alpha-decay}.

Let $(\lambda_n,\phi_n)$ be the eigenpairs of the fixed
operator $S=S(T)$, with $(\phi_n)$ forming an orthonormal basis of $H$ and the eigenvalues ordered increasingly. Let $\Pi_N$ be the spectral projection onto the first $N$ eigenfunctions. The square-root norm equivalence and
\eqref{eq:mittag-alpha-alpha-decay} give
\begin{equation}\label{eq:compact-frozen-kernel-tail}
\begin{aligned}
 \sup_{\delta\leq r\leq T}
 \|(I-\Pi_N)K_S(r)\|_{V'\to V}
 \leq C\sup_{\substack{n>N\\\delta\leq r\leq T}}
 \frac{\lambda_n r^{\alpha-1}}
 {(1+\lambda_n r^\alpha)^2}\leq\frac{C_\delta}{\lambda_{N+1}}
 \longrightarrow0.
\end{aligned}
\end{equation}
Since $\|g_u\|_{L^\infty(0,T;V')}\leq C\|u\|_Q$,
integration of \eqref{eq:compact-frozen-kernel-tail} yields
\[
 \|(I-\Pi_N)\mathcal C_T^\delta\|_{\mathcal L(Q,V)}
 \leq\frac{C_{\delta,T}}{\lambda_{N+1}}
 \longrightarrow0.
\]
Thus $\mathcal C_T^\delta$ is compact as the operator-norm
limit of the finite-rank operators $\Pi_N\mathcal C_T^\delta$.
Finally, \eqref{eq:compact-remainder-small-time} shows that
$\mathcal C_T$ is an operator-norm limit of compact operators
and is therefore compact.
\end{proof}

We can now rule out exact terminal displacement reachability at the critical exponent.

\begin{theorem}\label{thm:terminal-nonsurjectivity}
Under the hypotheses of Proposition~\ref{prop:compact-freezing},
the map $\mathcal E_T:Q\to V$ is not surjective:
\[
 \operatorname{Ran}\mathcal E_T\ne V.
\]
\end{theorem}

\begin{proof}
Using the isomorphism $S^{1/2}:V\to H$, define
\[
 M=S^{1/2}\mathcal E_T,\qquad
 M_0=S^{1/2}\mathcal E_T^S,\qquad
 D=S^{1/2}\mathcal C_T.
\]
These maps act from $Q$ to $H$, with $M=M_0+D$ and $D$ is compact by Proposition~\ref{prop:compact-freezing}. To rule out surjectivity of $M$, we construct a sequence of unit vectors in $H$ along which $M^*$ is not bounded below.

Use the eigenpairs of $S$ from the preceding proof and write $\beta_n=B^*\phi_n=(\phi_n(\nu_1),\ldots,\phi_n(\nu_m))$.
First, $\lambda_N\leq CN^2$. To see this, choose one edge $(0,\ell)$ and take the first $N$ Dirichlet sine functions on it, extended by zero to the other edges. Their span is contained in $V$, and every function $v$ in this span satisfies
\[
 \mathfrak s_T(v,v)\leq c_1\|v\|_V^2
 \leq c_1\bigl(1+\pi^2N^2/\ell^2\bigr)\|v\|_H^2.
\]
The min--max principle proves the claim. Summing the estimate in Lemma~\ref{lem:vertex-spectral-mass} over the selected vertices therefore gives
\begin{equation}\label{eq:averaged-vertex-traces}
 \sum_{n=1}^N|\beta_n|^2
 \leq C\lambda_N^{1/2}\leq CN.
\end{equation}
The boundedness of these averages implies that there exists a subsequence $n_k\to\infty$ such that $|\beta_{n_k}|$ remains bounded.

For $\lambda>0$, extend $K_\lambda$ by zero to $r<0$.
As in the proof of Lemma~\ref{lem:vertex-endpoint},
$\widehat K_\lambda(\xi)=(\lambda+(i\xi)^\alpha)^{-1}$.
Bounded zero extension from $H^{s_\alpha}(0,T)$ to
$H^{s_\alpha}(\mathbb R)$, followed by reflection and translation,
yields
\begin{align}
 \|K_\lambda(T-\cdot)\|_{(H^{s_\alpha}(0,T))'}^2
 &\leq C\|K_\lambda\|_{H^{-s_\alpha}(\mathbb R)}^2\notag\\
 &\leq C_\alpha\int_0^\infty
 \frac{\xi^{-2s_\alpha}}{(\lambda+\xi^\alpha)^2}\,d\xi
 \leq C_\alpha\lambda^{-3/2}.
 \label{eq:single-mode-dual-decay}
\end{align}
The integral is finite, and the substitution
$\xi=\lambda^{1/\alpha}r$ gives the scaling factor
$\lambda^{(1-2s_\alpha)/\alpha-2}=\lambda^{-3/2}$. For $u\in Q$, the spectral representation gives
\[
 (M_0u,\phi_n)_H
 =\lambda_n^{1/2}\int_0^T
 K_{\lambda_n}(T-t)\,\beta_n\cdot u(t)\,dt.
\]
Taking the norm of this functional on $Q$ and using
\eqref{eq:single-mode-dual-decay}, we obtain
\begin{equation}\label{eq:vanishing-modal-observation}
\begin{aligned}
 \|M_0^*\phi_n\|_Q
 &\leq \lambda_n^{1/2}|\beta_n|
 \|K_{\lambda_n}(T-\cdot)\|_{(H^{s_\alpha}(0,T))'}\leq C|\beta_n|\lambda_n^{-1/4}.
\end{aligned}
\end{equation}
Since $\lambda_{n_k}\to\infty$ and $|\beta_{n_k}|$ is bounded,
we have $\|M_0^*\phi_{n_k}\|_Q\to0$.
The orthonormal sequence $(\phi_{n_k})$ converges weakly to zero
in $H$, and compactness of $D^*$ gives
$\|D^*\phi_{n_k}\|_Q\to0$. Therefore,
\[
 \|M^*\phi_{n_k}\|_Q\longrightarrow0,\qquad
 \|\phi_{n_k}\|_H=1.
\]
If $M$ were surjective, its restriction to $(\ker M)^\perp$ would have a bounded inverse by the open mapping theorem. In particular, for each $z\in H$ there would be $u\in Q$ with $Mu=z$ and $\|u\|_Q\leq C\|z\|_H$. Then
\[
 \|z\|_H^2=(u,M^*z)_Q
 \leq C\|z\|_H\|M^*z\|_Q,
\]
contradicting the unit sequence constructed above.
Thus, neither $M$ nor $\mathcal E_T$ is surjective.
\end{proof}
The critical control space therefore admits energy solutions but cannot attain every prescribed displacement in $V$ at time $T$. This conclusion alone does not decide terminal displacement null
controllability. With $F=0$, let $G_T:V\times H\to V$ denote the uncontrolled terminal displacement map for the initial pair. Linearity gives
\[
 y(T)=G_T(a^0,a^1)+\mathcal E_Tu.
\]
Every admissible initial pair can be driven to zero displacement at time $T$ by some $u\in Q$ exactly when
\begin{equation}\label{eq:terminal-null-inclusion}
\operatorname{Ran}G_T\subseteq\operatorname{Ran}\mathcal E_T.
\end{equation}
Non-surjectivity of $\mathcal E_T$ does not settle this inclusion. A joint displacement--velocity target requires a separate terminal trace result, since the bound $y_t\in L^2(0,T;H)$ alone does not provide an $H$-valued trace $y_t(T)$. Nor do we require the state to remain zero beyond the terminal time.
\begin{remark}\label{rem:rough-controls}
Theorem~\ref{thm:terminal-nonsurjectivity} concerns the critical
control space $Q$, on which $\mathcal E_T$ is bounded into $V$.
For $0\leq s<s_\alpha$,
Theorem~\ref{thm:universal-sharpness} rules out a bounded extension of $\mathcal E_T$ from $H^s(0,T;\mathbb R^m)$ into $V$. If a terminal map is defined for such rougher controls in a weaker state topology, the preceding adjoint argument does not
apply directly to the class of controls whose terminal values belong to $V$. The modal decay nevertheless persists. As in
\eqref{eq:single-mode-dual-decay}, for $0\leq s<1/2$,
\[
 \|K_\lambda(T-\cdot)\|_{(H^s(0,T))'}^2
 \leq C\int_0^\infty
 \frac{\xi^{-2s}}{(\lambda+\xi^\alpha)^2}\,d\xi
 \leq C\lambda^{(1-2s)/\alpha-2}.
\]
Consequently, 
$\lambda^{1/2}\|K_\lambda(T-\cdot)\|_{(H^s(0,T))'}
 \leq C\lambda^{(1-2s)/(2\alpha)-1/2}
 \longrightarrow0 ~\text{as }\lambda\to\infty,$
since $\alpha>1$. At $s=s_\alpha$, the exponent is $-1/4$, as in \eqref{eq:vanishing-modal-observation}.
Whether exact terminal displacement reachability fails for these larger control classes remains open in the present analysis.
\end{remark}
\paragraph{Classical endpoint comparison.}
As $\alpha\downarrow1$, the critical exponent $s_\alpha$
tends to $1/4$. For the autonomous zero-data input map,
the proof of Lemma~\ref{lem:vertex-endpoint} also applies
at $\alpha=1$, with $K_{1,\lambda}(r)=e^{-\lambda r}$,
and gives the heat endpoint
$H^{1/4}(0,T;\mathbb R^m)\to C([0,T];V)$.
For general initial data, a fixed nonzero $a^1$ contributes
an additional source in the formal limit, since
$\partial_t^\alpha(y-a^0-ta^1)\to y_t-a^1$.
The usual heat problem with the original forcing is therefore
recovered only when $a^1=0$.

As $\alpha\uparrow2$, the critical exponent $s_\alpha$ tends
to zero, consistent with the classical energy setting for
$L^2(0,T)$ Neumann controls. On an interval $(0,L)$ with a
Dirichlet condition at one endpoint, Neumann control at the
other endpoint gives exact controllability of the pair
$(y(T),y_t(T))$ in $V\times H$ for $T\geq2L$
\cite{Russell,Lions88}; see also~\cite{GTZ}.
In particular, the terminal displacement map is surjective,
in contrast with Theorem~\ref{thm:terminal-nonsurjectivity}
for $1<\alpha<2$.

These comparisons do not assert uniform convergence of the
nonautonomous estimates as $\alpha\downarrow1$ or
$\alpha\uparrow2$. In particular, the sector separation factor
$\cos(\pi\alpha/4)$ vanishes at $\alpha=2$. For the classical
wave kernel
$K_{2,\lambda}(r)=\sin(\sqrt{\lambda}\,r)/\sqrt{\lambda}$,
we have
\[
 \|K_{2,\lambda}(T-\cdot)\|_{L^2(0,T)}^2
 =\frac{T}{2\lambda}
 -\frac{\sin(2\sqrt{\lambda}\,T)}{4\lambda^{3/2}}
 \sim\frac{T}{2\lambda}.
\]
The normalized modal observations thus need not tend to zero,
so the proof of Theorem~\ref{thm:terminal-nonsurjectivity}
does not extend to $\alpha=2$.

\subsection{Autonomous approximate displacement reachability}
Although exact displacement reachability fails, density of the terminal range in $V$ may still hold, depending on the eigenspaces of the operator and the choice of controlled vertices. The following spectral criterion adapts the analytic-duality and eigenspace argument used by Warma~\cite[Theorem~2.5 and Section~4]{WarmaBoundary} to the critical graph map in the energy topology.
\begin{proposition}\label{prop:autonomous-density}
Let $S$ be the positive self-adjoint full graph operator associated with
a real symmetric form satisfying \eqref{eq:symmetric-bounds}, and let
$\mathcal E_T^S:Q\to V$, $Q=H^{s_\alpha}(0,T;\mathbb R^m)$,
be its zero-data terminal displacement map. Then
\begin{equation}\label{eq:autonomous-density}
 \overline{\operatorname{Ran}\mathcal E_T^S}^{\,V}=V
 \quad\Longleftrightarrow\quad
 \ker(S-\lambda)\cap\ker B^*=\{0\}
 \quad\text{for every eigenvalue }\lambda\text{ of }S.
\end{equation}
Here $B^*\phi=(\phi(\nu_1),\ldots,\phi(\nu_m))$.
Thus the condition is injectivity of the joint trace map on each
eigenspace, including eigenspaces of dimension greater than one.
\end{proposition}

\begin{proof}
Since $S^{1/2}:V\to H$ is an isomorphism and
$\overline{\operatorname{Ran}M}^{\,H}=(\ker M^*)^\perp$
for $M=S^{1/2}\mathcal E_T^S:Q\to H$,
density is equivalent to $\ker M^*=\{0\}$.
Choose a real $H$-orthonormal eigenbasis $(\phi_n)$, put
$b_{nj}=\phi_n(\nu_j)$, and let $z_n=(z,\phi_n)_H$ for $z\in H$.
Since $Be_j\in V'$, where $e_j$ is the $j$th standard basis
vector of $\mathbb R^m$, the spectral norm equivalence gives
$\sum_n\lambda_n^{-1}|b_{nj}|^2
\leq C\|Be_j\|_{V'}^2<\infty$.
Consequently, by the Cauchy--Schwarz inequality,
\begin{equation}\label{eq:density-summability}
 \sum_n\frac{|b_{nj}z_n|}{\sqrt{\lambda_n}}
 \leq\left(\sum_n\frac{|b_{nj}|^2}{\lambda_n}\right)^{1/2}
 \|z\|_H<\infty.
\end{equation}
For $r>0$, define
\[
 q_j(r)=\sum_n\sqrt{\lambda_n}\,b_{nj}z_n
 r^{\alpha-1}E_{\alpha,\alpha}(-\lambda_n r^\alpha).
\]
Fix $0<\vartheta<\pi/\alpha-\pi/2$ and choose
$\pi\alpha/2<\vartheta_1<\pi-\alpha\vartheta$.
For $|\arg r|<\vartheta$, using the branch positive on the
positive real axis gives
$|\arg(-\lambda r^\alpha)|>\vartheta_1$.
The sectorial bound proved in
Proposition~\ref{prop:compact-freezing} therefore yields
\[
 |E_{\alpha,\alpha}(-\lambda r^\alpha)|
 \leq C(1+\lambda|r|^\alpha)^{-2}.
\]
On every compact subset of this sector away from zero,
the summands are bounded in absolute value by
$C|b_{nj}z_n|/\sqrt{\lambda_n}$, which is summable by
\eqref{eq:density-summability}.
The series consequently converges locally uniformly,
so $q_j$ is analytic for $r>0$.
Testing against $u\in C_c^\infty(0,T;\mathbb R^m)$ yields
\[
 (Mu,z)_H=\sum_{j=1}^m\int_0^T u_j(t)q_j(T-t)\,dt.
\]
If $M^*z=0$, each $q_j$ therefore vanishes on $(0,T)$
and, by analytic continuation, on $(0,\infty)$.

The sharper decay estimate
\eqref{eq:mittag-alpha-alpha-decay} gives
$\int_0^\infty|K_\lambda(r)|\,dr\leq C/\lambda$.
Together with \eqref{eq:density-summability}, this justifies
taking Laplace transforms term by term.
Hence, for every $\varpi>0$,
\[
 0=\int_0^\infty e^{-\varpi r}q_j(r)\,dr
 =\sum_n\frac{\sqrt{\lambda_n}\,b_{nj}z_n}
 {\varpi^\alpha+\lambda_n}.
\]
By \eqref{eq:density-summability}, the series
$F_j(w)=\sum_n
 \sqrt{\lambda_n}\,b_{nj}z_n/(w+\lambda_n)$
converges locally uniformly away from its possible poles $-\lambda_n$. Since it vanishes for $w>0$, it vanishes identically on their complement.
At every distinct eigenvalue $\lambda$, its residue is
\[
 \operatorname{Res}_{w=-\lambda}F_j(w)
 =\sqrt{\lambda}\sum_{n:\lambda_n=\lambda}b_{nj}z_n
 =\sqrt{\lambda}\,(B^*P_\lambda z)_j=0,
\]
where $P_\lambda$ is the orthogonal projection onto the
eigenspace $\ker(S-\lambda)$. If the stated injectivity condition holds, $P_\lambda z=0$ for every $\lambda$, and hence $z=0$.

Conversely, if a nonzero
$\phi\in\ker(S-\lambda)\cap\ker B^*$ exists, then
\[
 (Mu,\phi)_H
 =\sqrt{\lambda}\int_0^T K_\lambda(T-t)
 (u(t),B^*\phi)_{\mathbb R^m}\,dt=0,
 \qquad u\in Q.
\]
Thus $\phi\in\ker M^*$ and density fails.
\end{proof}
\begin{example}\label{ex:autonomous-density}
On $(0,L)$ take $S=-\partial_x^2+1$, with Dirichlet condition at $0$ and Neumann control at $L$. Its eigenfunctions are $\phi_n(x)=\sqrt{2/L}\sin((n+\tfrac12)\pi x/L)$, $n\geq0$, with simple eigenvalues $\lambda_n=1 ((n+\tfrac12)\pi/L)^2$ and $\phi_n(L)=(-1)^n\sqrt{2/L}\ne0$. Thus, the condition in \eqref{eq:autonomous-density} is satisfied for every eigenvalue. Proposition~\ref{prop:autonomous-density} gives a dense terminal range in $V$, whereas Theorem~\ref{thm:terminal-nonsurjectivity} shows that the range is proper. Hence, approximate displacement reachability is compatible with failure of exact displacement reachability at the critical exponent.

For comparison, consider a star graph with three equal edges $(0,L)$, oriented from their common centre, with Dirichlet leaves, $S=-\partial_x^2+1$ on every edge, and a control at the centre. The eigenfunction
\[
 \phi(x)=\bigl(\sin(\pi x/L),-\sin(\pi x/L),0\bigr)
\]
satisfies continuity at the centre and the Kirchhoff condition $\sum_{i=1}^3\phi_i'(0)=0$, but has zero controlled trace. Its eigenvalue is $1+\pi^2/L^2$, so the terminal range is not dense by Proposition~\ref{prop:autonomous-density}.
In this example the centre is the only free vertex.
\end{example}

The density criterion concerns the positive self-adjoint autonomous operator $S$, including a frozen symmetric operator. It makes no assertion for arbitrary nonsymmetric autonomous operators. The compact perturbation in Proposition~\ref{prop:compact-freezing} does not transfer this criterion to the nonautonomous map, since compact perturbations need not preserve injectivity of the adjoint, and hence need
not preserve density of range.

\section{Application to distributed and vertex optimal control}\label{sec:control}
This section applies the preceding regularity theory to distributed and vertex optimal control problems. Fractional boundary penalties and nonlocal
optimality conditions already occur for Dirichlet graph controls~\cite[Remark~4.2]{MML21}.
Distributed and boundary optimization for space--time fractional graph equations is also studied in~\cite{MML26}. Here the penalty for vertex controls is based on the critical Sobolev exponent established in the preceding regularity analysis.

Put $U=L^2(0,T;H)$ and let $Z$ denote the instantaneous input space
and $Q$ the corresponding space of time-dependent controls.
We consider the following two control settings:
\[
 \begin{array}{c|c|c}
 Z&Q&\mathsf B:Z\longrightarrow V'\\ \hline
 H&L^2(0,T;H)&\text{the canonical inclusion}\\
 \mathbb R^m&H^{s_\alpha}(0,T;\mathbb R^m)&
 \langle\mathsf Bq,v\rangle=\sum_{j=1}^m q_jv(\nu_j).
 \end{array}
\]
In the second setting, the $\nu_j$ are the selected free vertices,
including leaves.
For $Q=H^{s_\alpha}(0,T;\mathbb R^m)$, we use the inner product
\begin{equation}\label{eq:control-sobolev-inner-product}
 (u,h)_Q=\int_0^T u(t)\cdot h(t)\,dt
 +\int_0^T\!\int_0^T
 \frac{(u(t)-u(r))\cdot(h(t)-h(r))}
 {|t-r|^{1+2s_\alpha}}\,dr\,dt.
\end{equation}
The distributed setting uses the usual $L^2(0,T;H)$ inner product.

Let $Q_{\rm ad}\subset Q$ be nonempty, closed and convex, and fix
$\mu>0$, $F,y_d\in U$, $a^0\in V$ and $a^1\in H$. Consider
\begin{equation}\label{eq:control-problem}
 \min_{u\in Q_{\rm ad}}j(u),\qquad
 j(u)=\frac12\|y(u)-y_d\|_U^2+\frac\mu2\|u\|_Q^2,
\end{equation}
where the state is the weak solution of
\begin{equation}\label{eq:controlled-state}
 \partial_t^\alpha(y-a^0-ta^1)+\mathcal A(t)y
 =F+\mathsf Bu,\qquad
 y-a^0-ta^1\in H_\alpha(0,T;V').
\end{equation}
Theorem~\ref{thm:wellposed} gives a bounded linear map
$\mathcal T:Q\to U$ corresponding to homogeneous initial data and zero distributed forcing. Thus the control-to-state map is affine, with $y(u)=y_F+\mathcal T u$, where $y_F$ is the state
corresponding to $u=0$.
\begin{theorem}\label{thm:optimality}
Problem~\eqref{eq:control-problem} has a unique minimizer $\bar u$.
It is characterized by its state $\bar y=y(\bar u)$, the backward adjoint $p\in L^2(0,T;V)$ satisfying
\begin{equation}\label{eq:optimal-adjoint}
 \partial_{T-}^\alpha p+\mathcal A(t)^*p=\bar y-y_d
 \quad\text{in }L^2(0,T;V'),\qquad
 \mathcal R_Tp\in H_\alpha(0,T;V'),
\end{equation}
and the variational inequality
\begin{equation}\label{eq:optimal-inequality}
 \mu(\bar u,v-\bar u)_Q
 +\int_0^T(\mathsf B^*p(t),v(t)-\bar u(t))_Z\,dt\geq0,
 \qquad v\in Q_{\rm ad}.
\end{equation}
Here $\mathsf B^*:V\to Z$ is defined by
$(\mathsf B^*p,q)_Z=\langle\mathsf Bq,p\rangle$
for $p\in V$ and $q\in Z$.
In particular, $\mathsf B^*p=p$ for distributed controls, whereas
\[
 \mathsf B^*p(t)=
 \bigl(p(\nu_1,t),\ldots,p(\nu_m,t)\bigr)
\]
for vertex controls. The state and reflected adjoint have the regularity asserted by
Theorem~\ref{thm:wellposed}. In particular, the vertex traces in \eqref{eq:optimal-inequality} belong to
$L^\infty(0,T;\mathbb R^m)$.
\end{theorem}
\begin{proof}
The bounded affine state map makes $j$ continuous and weakly lower semicontinuous. Moreover, $j(u)\geq(\mu/2)\|u\|_Q^2$, so any minimizing sequence is bounded in $Q$. A weakly convergent subsequence has its limit in the closed convex set $Q_{\rm ad}$, and weak lower semicontinuity gives a minimizer. The quadratic penalty with $\mu>0$ ensures strict convexity and hence uniqueness.

By the affine structure of the control-to-state map,
\[
 j'(u)h=(y(u)-y_d,\mathcal Th)_U+\mu(u,h)_Q,
 \qquad h\in Q.
\]
Applying Theorem~\ref{thm:wellposed} to the reversed transpose form with zero initial data and distributed source $\mathcal R_T(\bar y-y_d)$, and reflecting the resulting solution in time, yields the adjoint satisfying \eqref{eq:optimal-adjoint}.

For $h\in Q$, let $z=\mathcal Th$, so that
$\partial_t^\alpha z+\mathcal A(t)z=\mathsf Bh$
with zero initial data. Testing the adjoint with $z$ and using Lemma~\ref{lem:duality} gives
\begin{align*}
 (\bar y-y_d,z)_U
 &=\int_0^T[\langle\partial_{T-}^\alpha p,z\rangle
             +\mathcal B_t(z,p)]\,dt\\
 &=\int_0^T[\langle\partial_t^\alpha z,p\rangle
             +\mathcal B_t(z,p)]\,dt=\int_0^T(\mathsf B^*p(t),h(t))_Z\,dt.
\end{align*}
Consequently, the first-order condition
$j'(\bar u)(v-\bar u)\geq0$ for all $v\in Q_{\rm ad}$
is precisely \eqref{eq:optimal-inequality}.
This condition is necessary and sufficient by convexity of $j$. The trace assertion follows from $p\in L^\infty(0,T;V)$ and continuity of vertex evaluation.
\end{proof}
The reflected fractional domain, together with
$p\in H^1(0,T;H)$, gives $p(T)=0$ in $H$. For $3/2<\alpha<2$, it also implies $p_t(T)=0$ in $V'$. At $\alpha=3/2$, the corresponding weighted zero-trace condition is
\[
 \int_0^T\frac{\|p_t(t)\|_{V'}^2}{T-t}\,dt<\infty.
\]
For $1<\alpha<3/2$, the reflected fractional domain supplies the terminal condition without asserting a terminal velocity trace.

\paragraph{The control metric and box constraints.}
Let $\mathcal R_Q:Q\to Q'$ be the Riesz map for the chosen inner product, and let $\iota_Q:L^2(0,T;Z)\to Q'$ be the canonical injection defined by
\[
 \langle\iota_Q f,h\rangle
 =\int_0^T(f(t),h(t))_Z\,dt,\qquad h\in Q.
\]
By the characterization of orthogonal projections onto closed convex sets, \eqref{eq:optimal-inequality} is equivalent to
\begin{equation}\label{eq:control-metric-projection}
 \bar u=P^Q_{Q_{\rm ad}}
 \bigl(-\mu^{-1}\mathcal R_Q^{-1}\iota_Q\mathsf B^*p\bigr).
\end{equation}
Without constraints this reduces to $\mu\mathcal R_Q\bar u+\iota_Q\mathsf B^*p=0$ in $Q'$. For distributed controls and pointwise bounds $u_-,u_+\in U$ with $u_-\leq u_+$, the $L^2(0,T;H)$ projection in
\eqref{eq:control-metric-projection} gives
$\bar u=\min\{u_+,\max\{u_-,-p/\mu\}\}$ almost everywhere.

For vertex controls, constant vectors $u_-\leq u_+$ define a nonempty closed convex set
\[
 Q_{\rm ad}=\{u\in H^{s_\alpha}(0,T;\mathbb R^m):
 u_-\leq u(t)\leq u_+\ \text{a.e.}\}.
\]
Closedness follows from the embedding
$Q\hookrightarrow L^2(0,T;\mathbb R^m)$ and almost-everywhere convergence of a subsequence. The projection is now taken in the Sobolev metric \eqref{eq:control-sobolev-inner-product}, whose nonlocal temporal term prevents a general pointwise
clipping formula.

\subsection{Adjoint vertex conditions}\label{sec:flux}
The forward conormal interpretation was given after
Theorem~\ref{thm:wellposed}. By transposition,
\[
 \langle\mathcal A(t)^*p,v\rangle
 =\mathcal B_t(v,p)
 =\int_\Gamma\bigl[(ap_x+bp)v_x+(dp_x+cp)v\bigr]\,dx.
\]
Thus the adjoint realization has combined flux $q_p^*=ap_x+bp$,
with
\begin{equation}\label{eq:adjoint-conormal}
 \begin{gathered}
 (A_H(t)^*p)_i=-(q_p^*)_i'+d_i p_i'+c_i p_i,\\
 \sum_{i\in I(v_j)}o_{ij}(q_p^*)_i(v_j)=0,
 \qquad v_j\in\mathcal V_F.
 \end{gathered}
\end{equation}
Its domain is characterized by $p\in V$, edgewise $H^1$ regularity of $q_p^*$ and these balances. In particular, state and adjoint functions vanish on $\mathcal V_D$ and are continuous at internal
vertices. For $v,p\in V$ with the corresponding flux regularity, Green's identity reads
\begin{align*}
 &(-q_v'+bv_x+cv,p)_H
 -(v,-(q_p^*)'+dp_x+cp)_H=\sum_i
 \bigl[v_i(q_p^*)_i-(q_v)_i p_i\bigr]_{0}^{\ell_i}.
\end{align*}
The contributions at $\mathcal V_D$ vanish, while continuity at the vertices allows the contributions from incident edges at each free vertex to be grouped as
$$v(v_j)\sum_{i\in I(v_j)}o_{ij}(q_p^*)_i(v_j)
-p(v_j)\sum_{i\in I(v_j)}o_{ij}(q_v)_i(v_j).$$
The form realization theorem after a coercive shift identifies this transposed realization with the Hilbert-space adjoint (see~\cite{Mugnolo}). The description includes $\mathcal V_D=\varnothing$.

At a.e.\ time $t$ for which $\partial_{T-}^\alpha p(t)\in H$,
\eqref{eq:optimal-adjoint} gives $\mathcal A(t)^*p(t)\in H$,
and hence $p(t)\in D(A_H(t)^*)$.
The balances in \eqref{eq:adjoint-conormal} are homogeneous
also at controlled vertices. At a controlled leaf, the adjoint
condition is $n(ap_x+bp)(\nu_k,t)=0$, generally a Robin-type
conormal condition even when the state has $d=0$ and Neumann
control. The observation remains $p(\nu_k,t)$, which is defined
by $p\in L^\infty(0,T;V)$ independently of this conditional
strong interpretation. The optimality system consists of the
variational equations \eqref{eq:controlled-state},
\eqref{eq:optimal-adjoint} and the variational inequality
\eqref{eq:optimal-inequality}.

The following example on an interval illustrates the change in the natural boundary condition under transposition.

\begin{example}\label{ex:leaf-adjoint}
Orient an interval $(0,L)$ from its Dirichlet endpoint $0$ to its
controlled endpoint $L$. Let $a=1$, $d=0$ and $b(x,t)=\beta(t)$,
where $\beta\in C([0,T])$ and
$|\beta(t)-\beta(s)|\leq\omega(|t-s|)$ with
\eqref{eq:weighted-dini}. Whenever the preceding strong
interpretation applies to the state and adjoint, the boundary
conditions are
\[
 \begin{array}{ll}
 y(0,t)=0,&y_x(L,t)=u(t),\\
 p(0,t)=0,&p_x(L,t)+\beta(t)p(L,t)=0.
 \end{array}
\]
The sign of the state input follows from $n(L)=1$, and the
observation in the control inequality is
$\mathsf B^*p(t)=p(L,t)$. The adjoint Robin term is present even
though the state has Neumann control and the drift is spatially
constant.
\end{example}

\section{Conclusion}\label{sec:conclusion}
We have identified the sharp temporal Sobolev regularity of Kirchhoff junction and Neumann boundary controls required to obtain energy solutions of time-fractional wave equations on finite metric graphs. The critical exponent $s_\alpha=(2-\alpha)/4$ is attained for nonautonomous operators with spatially bounded
principal and drift coefficients satisfying a weighted Dini condition in time and a bounded measurable potential. Its optimality is established for every fixed problem and every nonzero fixed control direction. The same exponent determines the transition between noncompactness and compactness of the terminal displacement map. Although exact terminal displacement
reachability fails in the energy space at the critical exponent, approximate displacement reachability in the positive self-adjoint autonomous setting is characterized by injectivity of the joint trace map on each eigenspace. The regularity theory also provides
a natural framework for quadratic optimal control with a critical Sobolev penalty for vertex inputs. The questions of weaker coefficient time regularity, terminal displacement null controllability and approximate displacement reachability for
general nonautonomous operators remain open in the present framework.

\section*{Acknowledgments}
The first author thanks BITS Pilani, K K Birla Goa Campus, for supporting this work through the New Faculty Seed Grant N5/25/1039.

\end{document}